# THE RELAXED STOCHASTIC MAXIMUM PRINCIPLE FOR PARTIALLY OBSERVED MEAN-FIELD SYSTEMS WITH REGIME SWITCHING

JAVAD ASADZADE, SHAHLAR MEHERREM, AND NAZIM MAHMUDOV

Abstract. We study a partially observed optimal control problem for mean-field stochastic systems with regime switching, with control in both the drift and the diffusion coefficient and a non-convex control domain. Admissible controls are relaxed (measure-valued) processes adapted to the observation filtration; the orthogonal martingale measure driving the relaxed state equation is realised on a fixed filtered probability space through a space–time white noise. We prove a chattering lemma under partial observation and show that the cost of any relaxed control is the limit of the costs of strict controls adapted to the same filtration, so that the strict and relaxed problems have the same value. We then prove a stochastic maximum principle for optimal relaxed controls, with first- and second-order adjoint equations and a conditional optimality condition. An explicit example with no optimal strict control illustrates the results and the role of the second-order term.

## 1. Introduction

The stochastic maximum principle (SMP) gives necessary conditions for optimality in stochastic control. Early versions are due to Kushner and Schweppe [20]. Peng [25] obtained the general SMP, with a second-order adjoint equation, for a controlled diffusion coefficient and a non-convex control domain (see also Mahmudov [22]); Tang and Li [27] treated random jumps. For mean-field systems see [1] (convex control domain), [10] (general case) and [2, 3] (infinite-dimensional spaces); for regime-switching systems, [14, 24].

Without a convexity condition of Filippov type, an optimal strict control need not exist. Relaxed (measure-valued) controls, which go back to Young [30], overcome this difficulty; they were brought into stochastic control by Fleming [17] and studied in depth in [15]. When the control enters the diffusion coefficient, the relaxed state equation is driven by an orthogonal martingale measure [16, 23]. Approximation results and optimality conditions for relaxed controls were obtained in [6, 7], for mean-field systems in [4, 5] and for regime switching in [13, 26].

Under partial observation, decisions are based on noisy observations of the state; see [8, 18, 21] and, for mean-field systems, [31]. General maximum principles for partially observed mean-field systems with controlled diffusion coefficient and non-convex control domain were derived in [11] (random jumps) and [12] (Markov chain).

To our knowledge, relaxed controls have not been studied for partially observed mean-field systems with regime switching. Two difficulties arise:

(i) relaxed controls, and the strict controls approximating them, must be adapted to the observation filtration;

(ii) with a controlled diffusion coefficient, the stochastic integrals of a chattering sequence do not converge in $L^2$ on a fixed Brownian motion (Remark 4.2), so the convergence of states and costs does not follow from a direct stability estimate.

Our contributions are as follows.

- *Strong formulation* (Sections 2–3). The observation is treated by the reference probability method, and the orthogonal martingale measure of every relaxed control is built from one space–time white noise via quantile functions (Lemma 3.2), on a single filtered probability space.

- *Approximation* (Section 4). A chattering lemma under partial observation (Lemma 4.1); convergence of the costs, by coupling each approximating strict control with a Brownian motion built from the white noise (Proposition 4.4); equality of the strict and relaxed values (Theorem 4.5).
- *Relaxed SMP* (Theorem 5.6). The proof uses a spike variation of the relaxed control, first- and second-order variations of the state and of the density process, and four adjoint systems as in [12], one of which needs additional mean-field terms (Remark 5.5).
- *An explicit example* (Section 6).

## 2. Preliminaries

Throughout, $T > 0$ is fixed, $\mathcal{I} = \{1, \dots, d\}$, and the control domain $U \subset \mathbb{R}$ is nonempty and compact. $\mathcal{P}(U)$ is the set of Borel probability measures on $U$ with the weak topology (a compact metrisable space), $\mathcal{B}(E)$ is the Borel $\sigma$-field of $E$, and $\nu(\varphi) := \int_U \varphi(a)\,\nu(da)$.

### 2.1. Probability space and driving processes.

On a complete probability space $(\Omega, \mathcal{F}, \mathbb{P})$ we are given three mutually independent objects:

- a one-dimensional standard Brownian motion $Y = (Y_t)_{0 \le t \le T}$ (the observation);
- a continuous-time Markov chain $\alpha = (\alpha_t)_{0 \le t \le T}$ on $\mathcal{I}$ with $\alpha_0 = i_0$ and generator $\Lambda = (\lambda_{ij})$, where $\lambda_{ij} \ge 0$ for $i \ne j$ and $\lambda_{ii} = -\sum_{j \ne i} \lambda_{ij}$;
- a Gaussian white noise $W$ on $[0,1] \times [0,T]$ (the noise driving the state): a centred Gaussian family $\{W(A) : A \in \mathcal{B}([0,1] \times [0,T])\}$ with $\mathbb{E}[W(A)W(A')] = \mathrm{Leb}(A \cap A')$.

With $\mathcal{N}$ the collection of $\mathbb{P}$-null sets, let $\mathbb{F} = (\mathcal{F}_t)$ and $\mathbb{F}^Y = (\mathcal{F}_t^Y)$ be given by

$$
\begin{aligned}
\mathcal{F}_t &:= \sigma\big(W(A \times (0,s]) : A \in \mathcal{B}([0,1]),\ s \le t\big) \vee \sigma(Y_s, \alpha_s : s \le t) \vee \mathcal{N}, \\
\mathcal{F}_t^Y &:= \sigma(Y_s, \alpha_s : s \le t) \vee \mathcal{N}.
\end{aligned}
$$

Both satisfy the usual conditions. $\mathbb{P}$ is a reference probability: $Y$ is a Brownian motion not depending on the control, so $\mathbb{F}^Y$ is fixed; the physical measure is introduced in Subsection 3.3.

For a progressively measurable $\varphi : \Omega \times [0,T] \times [0,1] \to \mathbb{R}$ in $L^2(d\mathbb{P} \otimes dt \otimes d\theta)$, the integral $\int_0^t\!\int_0^1 \varphi(s,\theta)\,W(d\theta, ds)$ is defined as in Walsh [29]. It is a continuous square-integrable $\mathbb{F}$-martingale, and the predictable covariation of two such integrals is $\int_0^t\!\int_0^1 \varphi\varphi'\,d\theta\,ds$. In particular,

$$B_t := W\big([0,1] \times [0,t]\big), \qquad 0 \le t \le T,$$

is a standard $\mathbb{F}$-Brownian motion.

For $i \ne j$ let $N_t^{ij}$ be the number of jumps of $\alpha$ from $i$ to $j$ in $(0,t]$ and

$$\widetilde{N}_t^{ij} := N_t^{ij} - \int_0^t \lambda_{ij} \mathbf{1}_{\{\alpha_{s-} = i\}}\,ds.$$

The $\widetilde{N}^{ij}$ are pairwise orthogonal purely discontinuous martingales with respect to $\mathbb{F}$ and $\mathbb{F}^Y$. We set

$$V_t := \sum_{i \ne j} N_t^{ij}, \qquad r_t := -\lambda_{\alpha_{t-}\alpha_{t-}} = \sum_{j \ne \alpha_{t-}} \lambda_{\alpha_{t-} j}, \qquad \widetilde{V}_t := V_t - \int_0^t r_s\,ds = \sum_{i \ne j} \widetilde{N}_t^{ij},$$

and $\bar{r} := \max_{i \in \mathcal{I}} |\lambda_{ii}|$.

### 2.2. Quantile functions.

The quantile function of $\nu \in \mathcal{P}(U)$ is

$$\kappa^\nu(\theta) := \inf\big\{a \in \mathbb{R} : \nu\big((-\infty, a]\big) \ge \theta\big\}, \qquad \theta \in (0,1].$$

(Q1) $\kappa^\nu$ is nondecreasing and takes its values in the support of $\nu$, hence in $U$.

(Q2) $\int_0^1 \varphi(\kappa^\nu(\theta))\,d\theta = \nu(\varphi)$ for every bounded Borel function $\varphi$ on $U$.

(Q3) If $\nu = \delta_a$, $a \in U$, then $\kappa^\nu \equiv a$.

(Q4) If $\nu_n \to \nu$ weakly, then $\kappa^{\nu_n}(\theta) \to \kappa^\nu(\theta)$ at every continuity point $\theta$ of $\kappa^\nu$, hence for all but countably many $\theta$; see, e.g., [28, Lemma 21.2].

(Q5) $(\nu, \theta) \mapsto \kappa^\nu(\theta)$ is jointly Borel on $\mathcal{P}(U) \times (0,1]$, since $\{\kappa^\nu(\theta) \le a\} = \{\nu((-\infty, a]) \ge \theta\}$.

### 2.3. **Assumptions.**

The coefficients are deterministic functions

$$b,\sigma,l:[0,T]\times\mathbb{R}\times\mathbb{R}\times\mathcal{I}\times U\to\mathbb{R},\qquad \gamma,c,h,f:[0,T]\times\mathbb{R}\times\mathbb{R}\times\mathcal{I}\to\mathbb{R},\qquad g:\mathbb{R}\times\mathbb{R}\times\mathcal{I}\to\mathbb{R},$$

with arguments $(t,x,\tilde{x},i,a)$; $\tilde{x}$ stands for the mean-field term, and subscripts $x,\tilde{x}$ denote partial derivatives.

(A1) $b,\sigma,\gamma,c,h$ are Borel measurable and bounded, twice continuously differentiable in $(x,\tilde{x})$ with bounded first- and second-order derivatives; $b$ and $\sigma$ are continuous in $a$.

(A2) $l,f,g$ are Borel measurable and twice continuously differentiable in $(x,\tilde{x})$ with bounded second-order derivatives; $l,f,g$ and their first-order derivatives in $(x,\tilde{x})$ are bounded on $\{x=\tilde{x}=0\}$; $l$ is continuous in $a$.

(A3) There is a nondecreasing $\varrho:[0,\infty)\to[0,\infty)$ with $\lim_{s\downarrow 0}\varrho(s)=0$ such that

$$|\sigma(t,x,\tilde{x},i,a)-\sigma(s,x,\tilde{x},i,a)|\le\varrho(|t-s|)\qquad\text{for all } s,t\in[0,T],\ (x,\tilde{x},i,a)\in\mathbb{R}^2\times\mathcal{I}\times U.$$

(A3) is used only in Section 4. Under (A1), $b,\sigma,\gamma,c,h$ are Lipschitz in $(x,\tilde{x})$, uniformly in the other variables. Under (A2), for $\phi\in\{l,f,g\}$, uniformly in the remaining (omitted) variables,

$$\begin{gathered}|\phi(x,\tilde{x})|\le C(1+|x|^2+|\tilde{x}|^2),\qquad |\phi_x(x,\tilde{x})|+|\phi_{\tilde{x}}(x,\tilde{x})|\le C(1+|x|+|\tilde{x}|),\\ |\phi(x,\tilde{x})-\phi(x',\tilde{x}')|\le C\big(1+|x|+|x'|+|\tilde{x}|+|\tilde{x}'|\big)\big(|x-x'|+|\tilde{x}-\tilde{x}'|\big).\end{gathered}\tag{2.1}$$

Throughout, $C$ is a constant depending only on $T$, $\Lambda$, $U$ and the bounds in (A1)–(A2); it may change from line to line.

## 3. Formulation of the problem

### 3.1. **Relaxed controls and the associated martingale measures.**

**Definition 3.1.** A *relaxed control* is a $\mathcal{P}(U)$-valued process $\mu=(\mu_t)_{0\le t\le T}$ such that, for every $\varphi\in C(U)$, the process $(\mu_t(\varphi))_{0\le t\le T}$ is $\mathbb{F}^Y$-progressively measurable; $\mathcal{R}$ denotes the set of relaxed controls. A *strict control* is a $U$-valued $\mathbb{F}^Y$-progressively measurable process $u$; $\mathcal{U}_{\mathrm{ad}}$ denotes the set of strict controls. Identifying $u$ with $(\delta_{u_t})_{0\le t\le T}$, we have $\mathcal{U}_{\mathrm{ad}}\subset\mathcal{R}$.

For $\mu\in\mathcal{R}$ write $\kappa_t^{\mu}(\theta):=\kappa^{\mu_t}(\theta)$. The orthogonal martingale measure driving the relaxed state equation is built from $W$, simultaneously for all relaxed controls.

**Lemma 3.2.** *Let $\mu\in\mathcal{R}$.*

(i) *$(\omega,t,\theta)\mapsto\kappa_t^{\mu}(\theta)$ is $U$-valued and measurable with respect to the product of the $\mathbb{F}^Y$-progressive $\sigma$-field and $\mathcal{B}((0,1])$.*

(ii) *For $A\in\mathcal{B}(U)$ and $t\in[0,T]$ set*

$$M_t^{\mu}(A):=\int_0^t\!\!\int_0^1\mathbf{1}_A\big(\kappa_s^{\mu}(\theta)\big)\,W(d\theta,ds).\tag{3.1}$$

*Then $M^{\mu}$ is a continuous orthogonal martingale measure with respect to $\mathbb{F}$, in the sense of [29, 16], with intensity $\mu_t(da)\,dt$: each $M^{\mu}(A)$ is a continuous square-integrable $\mathbb{F}$-martingale and*

$$\langle M^{\mu}(A),M^{\mu}(A')\rangle_t=\int_0^t\mu_s(A\cap A')\,ds,\qquad A,A'\in\mathcal{B}(U).$$

(iii) *For every bounded $\varphi:\Omega\times[0,T]\times U\to\mathbb{R}$ measurable with respect to the product of the $\mathbb{F}$-progressive $\sigma$-field and $\mathcal{B}(U)$,*

$$\int_0^t\!\!\int_U\varphi(s,a)\,M^{\mu}(da,ds)=\int_0^t\!\!\int_0^1\varphi\big(s,\kappa_s^{\mu}(\theta)\big)\,W(d\theta,ds),\qquad 0\le t\le T.\tag{3.2}$$

(iv) *If $\mu=\delta_u$ with $u\in\mathcal{U}_{\mathrm{ad}}$, then $M_t^{\mu}(A)=\int_0^t\mathbf{1}_A(u_s)\,dB_s$ and both sides of (3.2) equal $\int_0^t\varphi(s,u_s)\,dB_s$.*

*Proof.* (i) By (Q1), (Q5) and the $\mathbb{F}^Y$-progressive measurability of $\mu$.

(ii) By (i), the integrand in (3.1) is bounded and progressively measurable, so $M^\mu(A)$ is a continuous square-integrable martingale and, by (Q2),

$$\langle M^\mu(A), M^\mu(A')\rangle_t = \int_0^t\!\!\int_0^1 \mathbf{1}_{A\cap A'}\big(\kappa_s^\mu(\theta)\big)\,d\theta\,ds = \int_0^t \mu_s(A\cap A')\,ds.$$

Hence $M^\mu(A) \perp M^\mu(A')$ if $A\cap A' = \emptyset$, and $A \mapsto M_t^\mu(A)$ is $\sigma$-additive in $L^2(\mathbb{P})$.

(iii) (3.2) holds by definition for $\varphi(s,a) = \eta_s \mathbf{1}_A(a)$, $\eta$ bounded and progressively measurable; it extends by linearity and the isometry

$$\mathbb{E}\bigg|\int_0^t\!\!\int_U \varphi\,dM^\mu\bigg|^2 = \mathbb{E}\int_0^t\!\!\int_U \varphi(s,a)^2\,\mu_s(da)\,ds = \mathbb{E}\int_0^t\!\!\int_0^1 \varphi\big(s,\kappa_s^\mu(\theta)\big)^2\,d\theta\,ds.$$

(iv) By (Q3) and the definition of $B$. □

Construction (3.1) is in the spirit of the representation theorem of El Karoui and Méléard [16]; here $\mathbb{F}$ and $W$ do not depend on the control.

3.2. **State equation.** For $\mu \in \mathcal{R}$ the state solves the mean-field SDE with regime switching

$$\begin{aligned} dX_t = {} & \int_U b\big(t, X_t, \mathbb{E}[X_t], \alpha_t, a\big)\,\mu_t(da)\,dt + \int_U \sigma\big(t, X_t, \mathbb{E}[X_t], \alpha_t, a\big)\,M^\mu(da,dt) \\ & + \gamma\big(t, X_{t-}, \mathbb{E}[X_{t-}], \alpha_{t-}\big)\,dV_t + c\big(t, X_{t-}, \mathbb{E}[X_{t-}], \alpha_{t-}\big)\,d\widetilde{V}_t, \qquad X_0 = x_0 \in \mathbb{R}, \end{aligned} \tag{3.3}$$

which, by Lemma 3.2(iii), is equivalent to

$$\begin{aligned} dX_t = {} & \int_U b\big(t, X_t, \mathbb{E}[X_t], \alpha_t, a\big)\,\mu_t(da)\,dt + \int_0^1 \sigma\big(t, X_t, \mathbb{E}[X_t], \alpha_t, \kappa_t^\mu(\theta)\big)\,W(d\theta,dt) \\ & + \gamma\big(t, X_{t-}, \mathbb{E}[X_{t-}], \alpha_{t-}\big)\,dV_t + c\big(t, X_{t-}, \mathbb{E}[X_{t-}], \alpha_{t-}\big)\,d\widetilde{V}_t, \qquad X_0 = x_0. \end{aligned} \tag{3.4}$$

For $u \in \mathcal{U}_{\mathrm{ad}}$, by Lemma 3.2(iv), it reduces to the classical equation

$$\begin{aligned} dX_t = {} & b\big(t, X_t, \mathbb{E}[X_t], \alpha_t, u_t\big)\,dt + \sigma\big(t, X_t, \mathbb{E}[X_t], \alpha_t, u_t\big)\,dB_t \\ & + \gamma\big(t, X_{t-}, \mathbb{E}[X_{t-}], \alpha_{t-}\big)\,dV_t + c\big(t, X_{t-}, \mathbb{E}[X_{t-}], \alpha_{t-}\big)\,d\widetilde{V}_t, \qquad X_0 = x_0. \end{aligned} \tag{3.5}$$

3.3. **Observation and change of measure.** For $\mu \in \mathcal{R}$ and $X = X^\mu$ solving (3.4), let $Z = Z^\mu$ solve

$$dZ_t = Z_t\,h\big(t, X_t, \mathbb{E}[X_t], \alpha_t\big)\,dY_t, \qquad Z_0 = 1, \tag{3.6}$$

that is,

$$Z_t^\mu = \exp\bigg\{\int_0^t h\big(s, X_s^\mu, \mathbb{E}[X_s^\mu], \alpha_s\big)\,dY_s - \frac{1}{2}\int_0^t \big|h\big(s, X_s^\mu, \mathbb{E}[X_s^\mu], \alpha_s\big)\big|^2 ds\bigg\}.$$

**Proposition 3.3.** *Assume (A1) and let $\mu \in \mathcal{R}$.*

(i) *Equation (3.4) has a unique $\mathbb{F}$-adapted càdlàg solution $X^\mu$; the function $t \mapsto \mathbb{E}[X_t^\mu]$ is continuous, and $\sup_{\mu\in\mathcal{R}} \mathbb{E}\big[\sup_{t\le T} |X_t^\mu|^p\big] < \infty$ for every $p \ge 1$.*

(ii) *$Z^\mu$ is a positive $\mathbb{F}$-martingale, and $\sup_{\mu\in\mathcal{R}} \mathbb{E}\big[\sup_{t\le T}\big((Z_t^\mu)^p + (Z_t^\mu)^{-p}\big)\big] < \infty$ for every $p \ge 1$.*

*Proof.* (i) Replace $\mathbb{E}[X_t]$ by a given $m \in C([0,T])$. Then (3.4) has bounded coefficients, Lipschitz in $x$ (for the diffusion coefficient as a map $\mathbb{R} \to L^2(0,1)$, by (A1) and (Q2)), hence a unique solution $X^m$. By standard estimates, $m \mapsto \mathbb{E}[X_\cdot^m]$ is a contraction on $C([0,T])$ for a suitable weighted norm; its fixed point gives existence and uniqueness. The moment bound holds because the coefficients are bounded and $V_T$ has moments of all orders.

(ii) Since $h$ is bounded: Novikov's criterion and Doob's inequality. □

By Proposition 3.3(ii), $d\mathbb{P}^\mu/d\mathbb{P}|_{\mathcal{F}_T} := Z_T^\mu$ defines a probability $\mathbb{P}^\mu \sim \mathbb{P}$ on $(\Omega, \mathcal{F}_T)$, with expectation $\mathbb{E}^\mu$. By Girsanov's theorem,

$$\beta_t^\mu := Y_t - \int_0^t h\big(s, X_s^\mu, \mathbb{E}[X_s^\mu], \alpha_s\big)\, ds$$

is an $\mathbb{F}$-Brownian motion under $\mathbb{P}^\mu$, while $W$ remains a white noise and the $\widetilde{N}^{ij}$ remain martingales. Thus, under the physical measure $\mathbb{P}^\mu$, the controller observes $\alpha$ and the noisy observation

$$dY_t = h\big(t, X_t^\mu, \mathbb{E}[X_t^\mu], \alpha_t\big)\, dt + d\beta_t^\mu, \qquad Y_0 = 0. \tag{3.7}$$

### 3.4. Cost functional and control problems.

For $\mu \in \mathcal{R}$ put

$$m_t^\mu := \mathbb{E}[X_t^\mu], \qquad n_t^\mu := \mathbb{E}^\mu[X_t^\mu] = \mathbb{E}[Z_t^\mu X_t^\mu];$$

both are continuous on $[0, T]$. The cost functional is

$$\begin{aligned} J(\mu) := \mathbb{E}^\mu\Big[ &\int_0^T\!\!\int_U l\big(t, X_t^\mu, n_t^\mu, \alpha_t, a\big)\, \mu_t(da)\, dt \\ &+ \int_0^T f\big(t, X_{t-}^\mu, n_t^\mu, \alpha_{t-}\big)\, dV_t + g\big(X_T^\mu, n_T^\mu, \alpha_T\big)\Big], \end{aligned} \tag{3.8}$$

or, under $\mathbb{P}$, since $Z^\mu$ is a continuous martingale,

$$\begin{aligned} J(\mu) = \mathbb{E}\Big[ &\int_0^T Z_t^\mu \int_U l\big(t, X_t^\mu, n_t^\mu, \alpha_t, a\big)\, \mu_t(da)\, dt \\ &+ \int_0^T Z_t^\mu f\big(t, X_{t-}^\mu, n_t^\mu, \alpha_{t-}\big)\, dV_t + Z_T^\mu\, g\big(X_T^\mu, n_T^\mu, \alpha_T\big)\Big]. \end{aligned} \tag{3.9}$$

By (2.1) and Proposition 3.3, $J$ is well defined and bounded on $\mathcal{R}$; we write $J(u) := J(\delta_u)$ for $u \in \mathcal{U}_{\mathrm{ad}}$. We consider

$$\text{(S)}\ \text{ minimise } J(u) \text{ over } u \in \mathcal{U}_{\mathrm{ad}}, \qquad\qquad \text{(R)}\ \text{ minimise } J(\mu) \text{ over } \mu \in \mathcal{R},$$

and call $\mu^* \in \mathcal{R}$ *optimal* if $J(\mu^*) = \inf_{\mu \in \mathcal{R}} J(\mu)$. As in [12], the mean-field terms of the state and observation equations are expectations under $\mathbb{P}$, that of the cost under $\mathbb{P}^\mu$.

## 4. Approximation of relaxed controls by strict controls

### 4.1. A chattering lemma under partial observation.

Fix $\mu \in \mathcal{R}$ and $a_0 \in U$. For $n \geq 1$ let $\delta_n := T/n$, $t_j^n := j\delta_n$, $\Delta_j^n := (t_j^n, t_{j+1}^n]$, $j = 0, \ldots, n-1$, and

$$\bar{\mu}_0^n := \delta_{a_0}, \qquad \bar{\mu}_j^n := \frac{1}{\delta_n} \int_{\Delta_{j-1}^n} \mu_s\, ds \quad (1 \leq j \leq n-1), \tag{4.1}$$

$$u_0^n := a_0, \qquad u_t^n := \kappa^{\bar{\mu}_j^n}\Big(\frac{t - t_j^n}{\delta_n}\Big) \quad \text{for } t \in \Delta_j^n,\ j = 0, \ldots, n-1. \tag{4.2}$$

On $\Delta_j^n$, $u^n$ runs through the quantile function of the average of $\mu$ over $\Delta_{j-1}^n$; the delay by one interval makes $u^n$ adapted to $\mathbb{F}^Y$.

**Lemma 4.1** (Chattering lemma)**.** *Let $\mu \in \mathcal{R}$ and let $u^n$ be given by* (4.1)–(4.2)*. Then $u^n \in \mathcal{U}_{\mathrm{ad}}$ and, for every $\omega \in \Omega$:*

(i) *for all $\psi \in C([0,T])$, $\varphi \in C(U)$, with $w_\psi$ the modulus of continuity of $\psi$,*

$$\Big|\int_0^T \psi(t)\varphi(u_t^n)\, dt - \int_0^T \psi(t)\mu_t(\varphi)\, dt\Big| \leq 2\|\varphi\|_\infty\big(T\, w_\psi(\delta_n) + \|\psi\|_\infty \delta_n\big); \tag{4.3}$$

*consequently $\delta_{u_t^n}(da)\, dt \to \mu_t(da)\, dt$ weakly on $[0,T] \times U$;*

(ii) *for every bounded $\varphi : [0,T] \times U \to \mathbb{R}$, Borel in $t$ and continuous in $a$,*

$$\lim_{n\to\infty} \sup_{0 \leq t \leq T} \Big|\int_0^t \varphi(s, u_s^n)\, ds - \int_0^t\!\!\int_U \varphi(s, a)\, \mu_s(da)\, ds\Big| = 0. \tag{4.4}$$

*These statements being pathwise, $\varphi$ in* (ii) *may depend on $\omega$.*

*Proof.* Write $\delta, t_j, \Delta_j$ for $\delta_n, t_j^n, \Delta_j^n$.

First, $u^n$ is admissible: $\bar{\mu}_j^n$ is an $\mathcal{F}_{t_j}^Y$-measurable element of $\mathcal{P}(U)$; by (Q1) and (Q5), $u^n|_{\Omega \times \Delta_j}$ is $U$-valued and $\mathcal{F}_{t_j}^Y \otimes \mathcal{B}(\Delta_j)$-measurable. Hence $u^n \in \mathcal{U}_{\mathrm{ad}}$.

To prove (i), note that for $1 \le j \le n-1$ the substitution $\theta = (t - t_j)/\delta$ and (Q2) give

$$\int_{\Delta_j} \varphi(u_t^n)\, dt = \delta \int_0^1 \varphi\big(\kappa^{\bar{\mu}_j^n}(\theta)\big)\, d\theta = \delta\, \bar{\mu}_j^n(\varphi) = \int_{\Delta_{j-1}} \mu_s(\varphi)\, ds.$$

Replacing $\psi$ by $\psi(t_j)$ on $\Delta_{j-1} \cup \Delta_j$ costs at most $2w_\psi(\delta)\|\varphi\|_\infty \delta$ for each $j$; the contributions of $u^n$ on $\Delta_0$ and of $\mu$ on $\Delta_{n-1}$ are each at most $\|\psi\|_\infty \|\varphi\|_\infty \delta$. Summing over $j$ gives (4.3). Weak convergence follows, since the functions $\psi(t)\varphi(a)$ span a dense subspace of $C([0,T] \times U)$ and all measures have mass $T$.

To prove (ii), fix $\omega$, $\varphi$, and let $K := \|\varphi\|_\infty$. The map $t \mapsto \varphi(t, \cdot)$ is Borel from $[0,T]$ into the separable Banach space $C(U)$. By Lusin's theorem, for $\eta > 0$ there is a compact $K_\eta \subset [0,T]$ with $\mathrm{Leb}([0,T] \setminus K_\eta) \le \eta$ on which it is continuous; extending affinely across the gaps of $K_\eta$ gives $\varphi_\eta \in C([0,T] \times U)$ with $\|\varphi_\eta\|_\infty \le K$ and $\varphi_\eta = \varphi$ on $K_\eta \times U$. Let

$$F_n(t) := \int_0^t \varphi(s, u_s^n)\, ds - \int_0^t \mu_s\big(\varphi(s, \cdot)\big)\, ds,$$

and define $F_n^\eta$ likewise with $\varphi_\eta$. Both $\delta_{u_s^n}(da)\, ds$ and $\mu_s(da)\, ds$ have Lebesgue time marginal, so $|F_n - F_n^\eta| \le 4K\eta$. By (i), approximating $\mathbf{1}_{[0,t]}$ by continuous functions, $F_n^\eta(t) \to 0$. Hence $F_n(t) \to 0$ for every $t$, uniformly in $t$ because the $F_n$ are $2K$-Lipschitz. $\square$

*Remark* 4.2. With a controlled diffusion coefficient, the weak convergence in Lemma 4.1 does not imply that $\int_0^t \sigma(u_s^n)\, dB_s$ converges in $L^2(\mathbb{P})$. Let $U = \{a_1, a_2\}$, $a_1 < a_2$, $\sigma = \sigma(a)$ with $\sigma(a_1) \ne \sigma(a_2)$, and $\mu_t \equiv \frac{1}{2}(\delta_{a_1} + \delta_{a_2})$. On each $\Delta_j^n$, $j \ge 1$, $u^n$ equals $a_1$ on the first half and $a_2$ on the second half, and

$$\mathbb{E}\bigg|\int_0^T \big(\sigma(u_s^n) - \sigma(u_s^{2n})\big)\, dB_s\bigg|^2 = |\sigma(a_1) - \sigma(a_2)|^2\ \mathrm{Leb}\{s : u_s^n \ne u_s^{2n}\} \longrightarrow \tfrac{1}{2}\, T\, |\sigma(a_1) - \sigma(a_2)|^2,$$

so the sequence is not Cauchy in $L^2(\mathbb{P})$. The proof of Proposition 4.4 therefore uses a coupling in which the Brownian motion depends on $n$.

4.2. **Convergence of the costs.** The cost of a strict control depends on the driving Brownian motion only through its law:

**Lemma 4.3.** *Assume (A1)–(A2). Let $u \in \mathcal{U}_{\mathrm{ad}}$, let $B'$ be a standard Brownian motion on $(\Omega, \mathcal{F}, \mathbb{P})$ independent of $(Y, \alpha)$, and $\mathcal{G}_t' := \sigma(B_s' : s \le t) \vee \mathcal{F}_t^Y$. Then (3.5) with $B'$ in place of $B$ has a unique $(\mathcal{G}_t')$-adapted solution $X'$. If $Z'$ solves (3.6) with $X'$, then the right-hand side of (3.9), evaluated at $(X', Z')$ and $\mu = \delta_u$, equals $J(u)$.*

*Proof.* Write $u_t = \Phi(t, Y, \alpha)$ and replace $\mathbb{E}[X_t]$ by a fixed $m \in C([0,T])$. Then (3.5), (3.6) is pathwise unique, so by the Yamada–Watanabe theorem [19] its solution is $F_m(B, Y, \alpha)$ for a measurable $F_m$. Since $(B', Y, \alpha) \stackrel{d}{=} (B, Y, \alpha)$, the map $m \mapsto$ (mean of the solution) is the same for $B$ and $B'$, and so is its fixed point (Proposition 3.3). Hence $(X', Z', Y, \alpha) \stackrel{d}{=} (X^u, Z^u, Y, \alpha)$, and the right-hand side of (3.9) depends only on this law. $\square$

**Proposition 4.4.** *Assume (A1)–(A3). Let $\mu \in \mathcal{R}$ and $(u^n)_{n \ge 1} \subset \mathcal{U}_{\mathrm{ad}}$ be given by (4.1)–(4.2). Then*

$$\lim_{n \to \infty} J(u^n) = J(\mu).$$

*Proof.* Write $X := X^\mu$, $Z := Z^\mu$, $m_t := \mathbb{E}[X_t]$, $n_t := \mathbb{E}[Z_t X_t]$, $\kappa_s := \kappa_s^\mu$; $\delta, t_j, \Delta_j$ for $\delta_n, t_j^n, \Delta_j^n$; and $\kappa_s^n(\theta) := \kappa^{\bar{\mu}_j^n}(\theta)$ for $s \in \Delta_j$, so that $u_s^n = \kappa_s^n((s - t_j)/\delta)$ on $\Delta_j$.

We first couple $u^n$ with a Brownian motion built from $W$: let $B_0^n := 0$ and

$$B_t^n := W\big([0,1] \times [0, t_j]\big) + W\Big(\big[0, \tfrac{t - t_j}{\delta}\big] \times \Delta_j\Big) \qquad \text{for } t \in \Delta_j,\ j = 0, \ldots, n-1$$

(continuous version). Increments of $B^n$ over disjoint time intervals are values of $W$ on disjoint sets, and $B^n_t - B^n_s$ has variance $t-s$; so $B^n$ is a standard Brownian motion. It is a functional of $W$, hence independent of $(Y,\alpha)$. Let $\mathcal{G}^n_t := \sigma(B^n_s : s \le t) \vee \mathcal{F}^Y_t$, let $\widehat{X} = \widehat{X}^n$ be the $(\mathcal{G}^n_t)$-adapted solution of (3.5) with $(u^n, B^n)$ in place of $(u,B)$, $\widehat{Z} = \widehat{Z}^n$ the associated solution of (3.6), and $\widehat{m}_t := \mathbb{E}[\widehat{X}_t]$, $\widehat{n}_t := \mathbb{E}[\widehat{Z}_t\widehat{X}_t]$. By Lemma 4.3,

$$
\begin{aligned}
J(u^n) = \mathbb{E}\Big[ &\int_0^T \widehat{Z}_t\, l\big(t, \widehat{X}_t, \widehat{n}_t, \alpha_t, u^n_t\big)\, dt \\
&+ \int_0^T \widehat{Z}_t f\big(t, \widehat{X}_{t-}, \widehat{n}_t, \alpha_{t-}\big)\, dV_t + \widehat{Z}_T g\big(\widehat{X}_T, \widehat{n}_T, \alpha_T\big)\Big],
\end{aligned}
\tag{4.5}
$$

and the estimates of Proposition 3.3 hold for $(\widehat{X}, \widehat{Z})$ with the same constants. We shall prove

$$
\Psi_n := \sup_{0\le t\le T} \mathbb{E}\big|\widehat{X}^n_t - X_t\big|^2 \longrightarrow 0 \qquad \text{as } n \to \infty. \tag{4.6}
$$

To relate the integrals against $B^n$ and against $W$, let $\mathcal{A}_j := \sigma\big(W(A) : A \in \mathcal{B}([0,1]\times[0,t_j])\big) \vee \sigma(Y,\alpha) \vee \mathcal{N}$ and let $G : \Omega \times (0,1] \to \mathbb{R}$ be bounded and $\mathcal{A}_j \otimes \mathcal{B}((0,1])$-measurable. Then

$$
\int_{\Delta_j} G\Big(\frac{s-t_j}{\delta}\Big)\, dB^n_s = \int_{\Delta_j}\int_0^1 G(\theta)\, W(d\theta, ds) \qquad \mathbb{P}\text{-a.s.} \tag{4.7}
$$

Both integrals are well defined, since $W$ on $[0,1]\times\Delta_j$ is independent of $\mathcal{A}_j$. For $G = \xi \mathbf{1}_{(\theta_1,\theta_2]}$ with $\xi$ bounded and $\mathcal{A}_j$-measurable, both sides equal $\xi\, W((\theta_1,\theta_2]\times\Delta_j)$; the general case follows by linearity and the common isometry, both sides having second moment $\delta\, \mathbb{E}\int_0^1 G(\theta)^2 d\theta$.

We split the difference of the stochastic integrals on each $\Delta_j$ into three terms; let

$$
G^1_j(\theta) := \sigma\big(t_j, \widehat{X}_{t_j}, \widehat{m}_{t_j}, \alpha_{t_j}, \kappa^{\bar{\mu}^n_j}(\theta)\big), \qquad G^2_j(\theta) := \sigma\big(t_j, X_{t_j}, m_{t_j}, \alpha_{t_j}, \kappa^{\bar{\mu}^n_j}(\theta)\big);
$$

both are bounded and $\mathcal{A}_j \otimes \mathcal{B}((0,1])$-measurable, because $\widehat{X}_{t_j}$, $X_{t_j}$, $\bar{\mu}^n_j$ are $\mathcal{A}_j$-measurable. Applying (4.7) to $G^1_j$,

$$
S_j := \int_{\Delta_j} \sigma\big(s, \widehat{X}_s, \widehat{m}_s, \alpha_s, u^n_s\big)\, dB^n_s - \int_{\Delta_j}\int_0^1 \sigma\big(s, X_s, m_s, \alpha_s, \kappa_s(\theta)\big)\, W(d\theta, ds) = S^1_j + S^2_j + S^3_j,
$$

$$
\begin{aligned}
S^1_j &:= \int_{\Delta_j} \Big[\sigma\big(s, \widehat{X}_s, \widehat{m}_s, \alpha_s, u^n_s\big) - \sigma\big(t_j, \widehat{X}_{t_j}, \widehat{m}_{t_j}, \alpha_{t_j}, u^n_s\big)\Big]\, dB^n_s, \\
S^2_j &:= \int_{\Delta_j}\int_0^1 \big[G^1_j(\theta) - G^2_j(\theta)\big]\, W(d\theta, ds), \\
S^3_j &:= \int_{\Delta_j}\int_0^1 \Big[G^2_j(\theta) - \sigma\big(s, X_s, m_s, \alpha_s, \kappa_s(\theta)\big)\Big]\, W(d\theta, ds).
\end{aligned}
$$

Each $S^i_j$ is $\mathcal{A}_{j+1}$-measurable with $\mathbb{E}[S^i_j \mid \mathcal{A}_j] = 0$: the integrand of $S^1_j$ is adapted to $\mathcal{A}_j \vee \sigma(B^n_r - B^n_{t_j} : r \le s)$, for which $B^n - B^n_{t_j}$ is a Brownian motion on $\Delta_j$, and $W$ is a white noise for $\mathcal{F}_s \vee \sigma(Y,\alpha)$. Hence the $S_j$ are orthogonal in $L^2(\mathbb{P})$ and

$$
\mathbb{E}\Big|\sum_{j<k} S_j\Big|^2 = \sum_{j<k} \mathbb{E}|S_j|^2 \le 3 \sum_{j<k} \big(\mathbb{E}|S^1_j|^2 + \mathbb{E}|S^2_j|^2 + \mathbb{E}|S^3_j|^2\big), \qquad 1 \le k \le n. \tag{4.8}
$$

We now bound these terms. The coefficients being bounded, for $s \in \Delta_j$,

$$
\mathbb{E}|\widehat{X}_s - \widehat{X}_{t_j}|^2 + \mathbb{E}|X_s - X_{t_j}|^2 + |\widehat{m}_s - \widehat{m}_{t_j}|^2 + |m_s - m_{t_j}|^2 \le C\delta, \qquad \mathbb{P}(\alpha_s \ne \alpha_{t_j}) \le \bar{r}\delta.
$$

With (A1) and (A3),

$$
\mathbb{E}\Big[\sup_{a\in U} \big|\sigma(s, X_s, m_s, \alpha_s, a) - \sigma(t_j, X_{t_j}, m_{t_j}, \alpha_{t_j}, a)\big|^2\Big] \le C\big(\varrho(\delta)^2 + \delta\big), \qquad s \in \Delta_j,
$$

and likewise for $(\widehat{X}, \widehat{m})$. With $\psi(t) := \mathbb{E}|\widehat{X}_t - X_t|^2 \geq |\widehat{m}_t - m_t|^2$,

$$
\begin{aligned}
&\mathbb{E}|S_j^1|^2 \leq C\delta\big(\varrho(\delta)^2 + \delta\big), \qquad \mathbb{E}|S_j^2|^2 \leq C\delta\,\psi(t_j), \\
&\mathbb{E}|S_j^3|^2 \leq C\delta\big(\varrho(\delta)^2 + \delta\big) + 2\,\mathbb{E}\int_{\Delta_j}\int_0^1 \big|\sigma\big(s, X_s, m_s, \alpha_s, \kappa_s^n(\theta)\big) - \sigma\big(s, X_s, m_s, \alpha_s, \kappa_s(\theta)\big)\big|^2 d\theta\, ds.
\end{aligned}
\tag{4.9}
$$

For the last term, let $s \in \Delta_{j(n,s)}^n$. Since $\Delta_{j-1} \subset [s - 2\delta, s]$, the Lebesgue differentiation theorem, applied pathwise to a countable dense subset of $C(U)$, gives $\bar{\mu}_{j(n,s)}^n \to \mu_s$ weakly for a.e. $s$. By (Q4) and Fubini, $\kappa_s^n(\theta) \to \kappa_s(\theta)$ for a.e. $(s, \theta)$, and dominated convergence yields

$$
e_n := \mathbb{E}\int_0^T\int_0^1 \big|\sigma\big(s, X_s, m_s, \alpha_s, \kappa_s^n(\theta)\big) - \sigma\big(s, X_s, m_s, \alpha_s, \kappa_s(\theta)\big)\big|^2 d\theta\, ds \longrightarrow 0. \tag{4.10}
$$

We now prove (4.6): for $t \in \Delta_k$, subtracting (3.4) from the equation of $\widehat{X}$,

$$
\begin{aligned}
\widehat{X}_t - X_t = {} & \int_0^t \big[b(s, \widehat{X}_s, \widehat{m}_s, \alpha_s, u_s^n) - b(s, X_s, m_s, \alpha_s, u_s^n)\big]\, ds + R_t^n + \sum_{j<k} S_j + \rho_t \\
& + \int_0^t \big[\gamma(s, \widehat{X}_{s-}, \widehat{m}_s, \alpha_{s-}) - \gamma(s, X_{s-}, m_s, \alpha_{s-})\big]\, dV_s \\
& + \int_0^t \big[c(s, \widehat{X}_{s-}, \widehat{m}_s, \alpha_{s-}) - c(s, X_{s-}, m_s, \alpha_{s-})\big]\, d\widetilde{V}_s,
\end{aligned}
$$

where

$$
R_t^n := \int_0^t \Big[b(s, X_s, m_s, \alpha_s, u_s^n) - \int_U b(s, X_s, m_s, \alpha_s, a)\, \mu_s(da)\Big]\, ds
$$

and $\rho_t$, the difference of the two stochastic integrals over $(t_k, t]$, satisfies $\mathbb{E}|\rho_t|^2 \leq C\delta$. By Lemma 4.1(ii), applied pathwise to $\varphi(s, a) = b(s, X_s, m_s, \alpha_s, a)$, and bounded convergence, $\varepsilon_n' := \mathbb{E}[\sup_t |R_t^n|^2] \to 0$. The jump terms are estimated in the filtration $\mathcal{K}_t := \sigma\big(W(A) : A \in \mathcal{B}([0, 1] \times [0, T])\big) \vee \mathcal{F}_t^Y$, to which $\widehat{X}$, $X$ are adapted and for which $\widetilde{V}$ is still a martingale with predictable quadratic variation $\int_0^{\cdot} r_s\, ds$. The Lipschitz continuity of $b, \gamma, c$ and (4.8)–(4.10) give

$$
\psi(t) \leq C\int_0^t \psi(s)\, ds + C\delta\sum_{j<k} \psi(t_j) + \varepsilon_n, \qquad \varepsilon_n := C\big(\varepsilon_n' + \varrho(\delta_n)^2 + \delta_n + e_n\big) \longrightarrow 0.
$$

With $\bar{\psi}(t) := \sup_{s \leq t} \psi(s)$ (nondecreasing), $\delta\sum_{j<k} \psi(t_j) \leq \int_0^t \bar{\psi}(s)\, ds$, so $\bar{\psi}(t) \leq 2C\int_0^t \bar{\psi}(s)\, ds + \varepsilon_n$ and, by Gronwall, $\Psi_n = \bar{\psi}(T) \leq \varepsilon_n e^{2CT} \to 0$.

The density processes converge as well: let $\widehat{h}_s := h(s, \widehat{X}_s, \widehat{m}_s, \alpha_s)$ and $h_s := h(s, X_s, m_s, \alpha_s)$. Then

$$
\widehat{Z}_t - Z_t = \int_0^t (\widehat{Z}_s - Z_s)\,\widehat{h}_s\, dY_s + \int_0^t Z_s(\widehat{h}_s - h_s)\, dY_s,
$$

with $Y$ a $(\mathcal{K}_t)$-Brownian motion. Since $|\widehat{h}_s - h_s| \leq 2\|h\|_\infty \wedge C(|\widehat{X}_s - X_s| + |\widehat{m}_s - m_s|)$, the Cauchy–Schwarz inequality and Proposition 3.3(ii) give $\mathbb{E}[Z_s^2|\widehat{h}_s - h_s|^2] \leq C\Psi_n^{1/2}$, and Gronwall's inequality yields

$$
\sup_{0 \leq t \leq T} \mathbb{E}|\widehat{Z}_t^n - Z_t|^2 \leq C\,\Psi_n^{1/2} \longrightarrow 0. \tag{4.11}
$$

By (4.6), (4.11) and the moment estimates, $\sup_t |\widehat{n}_t - n_t| \to 0$.

Finally, we pass to the limit in (4.5). By (2.1), Hölder's inequality, Proposition 3.3, (4.6) and (4.11),

$$
\mathbb{E}\int_0^T \Big|\widehat{Z}_t\, l\big(t, \widehat{X}_t, \widehat{n}_t, \alpha_t, u_t^n\big) - Z_t\, l\big(t, X_t, n_t, \alpha_t, u_t^n\big)\Big|\, dt \longrightarrow 0.
$$

For a.e. $\omega$, the function $\varphi(t,a) := Z_t\, l(t, X_t, n_t, \alpha_t, a)$ is bounded, Borel in $t$ and continuous in $a$; by Lemma 4.1(ii),

$$\int_0^T Z_t\, l\big(t, X_t, n_t, \alpha_t, u_t^n\big)\, dt \longrightarrow \int_0^T Z_t \int_U l\big(t, X_t, n_t, \alpha_t, a\big)\, \mu_t(da)\, dt \qquad \mathbb{P}\text{-a.s.},$$

and in $L^1(\mathbb{P})$ by dominated convergence. The $f$-term, rewritten as $\mathbb{E}\int_0^T \widehat{Z}_t f(t, \widehat{X}_t, \widehat{n}_t, \alpha_t)\, r_t\, dt$ via the compensator of $V$, is treated in the same way; the terminal term converges by (2.1), (4.6), (4.11). Comparing with (3.9), $J(u^n) \to J(\mu)$. $\square$

**Theorem 4.5.** *Assume (A1)–(A3). Then*

$$\inf_{u \in \mathcal{U}_{\mathrm{ad}}} J(u) = \inf_{\mu \in \mathcal{R}} J(\mu).$$

*In particular, a strict control optimal for* (S) *is also optimal for* (R).

*Proof.* $\mathcal{U}_{\mathrm{ad}} \subset \mathcal{R}$ gives $\inf_{\mathcal{R}} J \le \inf_{\mathcal{U}_{\mathrm{ad}}} J$. Conversely, for $\mu \in \mathcal{R}$, Proposition 4.4 gives $u^n \in \mathcal{U}_{\mathrm{ad}}$ with $J(u^n) \to J(\mu)$, so $\inf_{\mathcal{U}_{\mathrm{ad}}} J \le J(\mu)$; take the infimum over $\mu$. $\square$

*Remark* 4.6. We do not address the existence of an optimal relaxed control. In the fully observed case it follows from compactness arguments [17, 15]; under partial observation these yield a limit in law which need not be adapted to the observation filtration. In Section 5 existence is therefore assumed, as in [12] for strict controls.

## 5. The relaxed stochastic maximum principle

Throughout this section (A1)–(A2) hold and $\mu^* \in \mathcal{R}$ is optimal for (R). We write

$$\begin{gathered} X^* := X^{\mu^*}, \qquad Z^* := Z^{\mu^*}, \qquad \mathbb{P}^* := \mathbb{P}^{\mu^*}, \qquad \beta^* := \beta^{\mu^*}, \\ \kappa_t^* := \kappa_t^{\mu^*}, \qquad m_t^* := \mathbb{E}[X_t^*], \qquad n_t^* := \mathbb{E}^*[X_t^*], \end{gathered}$$

with $\mathbb{E}^*$ the expectation under $\mathbb{P}^*$.

5.1. **Notation.** Along the optimal trajectory, for $\phi \in \{b, \sigma\}$ and their derivatives,

$$\phi(t,a) := \phi\big(t, X_t^*, m_t^*, \alpha_t, a\big), \qquad \bar{\phi}(t) := \int_U \phi(t,a)\, \mu_t^*(da), \qquad \phi(t;\theta) := \phi\big(t, \kappa_t^*(\theta)\big),$$

$l(t,a) := l(t, X_t^*, n_t^*, \alpha_t, a)$, $\bar{l}(t) := \int_U l(t,a)\, \mu_t^*(da)$; for $\phi \in \{\gamma, c, h\}$, $\phi(t) := \phi(t, X_t^*, m_t^*, \alpha_t)$; $f(t) := f(t, X_t^*, n_t^*, \alpha_t)$, $g(T) := g(X_T^*, n_T^*, \alpha_T)$; the same conventions apply to derivatives. For functions $\eta, \eta'$ of $\theta \in (0,1]$,

$$\langle \eta, \eta' \rangle := \int_0^1 \eta(\theta) \eta'(\theta)\, d\theta, \qquad \|\eta\|^2 := \langle \eta, \eta \rangle,$$

and $\sigma(t), \sigma_x(t), \ldots$ denote the functions $\theta \mapsto \sigma(t;\theta)$, $\theta \mapsto \sigma_x(t;\theta), \ldots$; by (Q2), $\|\sigma_x(t)\|^2 = \int_U \sigma_x(t,a)^2 \mu_t^*(da)$. For a family $k = (k^{ij})_{i \ne j}$ of predictable processes,

$$k_t \bullet d\widetilde{N}_t := \sum_{i \ne j} k_t^{ij}\, d\widetilde{N}_t^{ij}, \qquad [k]_t := \sum_{j \ne \alpha_{t-}} \lambda_{\alpha_{t-} j}\, k_t^{\alpha_{t-} j};$$

if the $k^{ij}$ do not depend on $(i,j)$, then $k_t \bullet d\widetilde{N}_t = k_t\, d\widetilde{V}_t$ and $[k]_t = k_t r_t$.

Under $\mathbb{P}^*$, $\beta^*$ is a Brownian motion, $W$ a white noise and the $\widetilde{N}^{ij}$ are martingales. We use the spaces: $\mathcal{S}^2$ of $\mathbb{F}$-adapted càdlàg $\eta$ with $\mathbb{E}^*[\sup_t |\eta_t|^2] < \infty$; $\mathcal{H}^2$ of real progressively measurable $\eta$ with $\mathbb{E}^* \int_0^T |\eta_t|^2 dt < \infty$; $\mathcal{H}_W^2$ of progressively measurable $\eta : \Omega \times [0,T] \times (0,1] \to \mathbb{R}$ with $\mathbb{E}^* \int_0^T \|\eta_t\|^2 dt < \infty$; and $\mathcal{H}_N^2$ of predictable $k = (k^{ij})_{i \ne j}$ with $\mathbb{E}^* \int_0^T \sum_{i \ne j} |k_t^{ij}|^2 \lambda_{ij} \mathbf{1}_{\{\alpha_{t-} = i\}}\, dt < \infty$.

5.2. **Spike variation and variational equations.** We perturb $\mu^*$ by a spike variation. Fix $a \in U$, $\tau \in [0,T)$, $A \in \mathcal{F}^Y_\tau$ and, for $\varepsilon \in (0, T-\tau)$, set

$$I_\varepsilon(t) := \mathbf{1}_A \mathbf{1}_{(\tau,\tau+\varepsilon]}(t), \qquad \mu^\varepsilon_t := I_\varepsilon(t)\,\delta_a + \bigl(1 - I_\varepsilon(t)\bigr)\mu^*_t, \qquad 0 \le t \le T.$$

Then $\mu^\varepsilon \in \mathcal{R}$. Write $X^\varepsilon := X^{\mu^\varepsilon}$, $Z^\varepsilon := Z^{\mu^\varepsilon}$, $m^\varepsilon_t := \mathbb{E}[X^\varepsilon_t]$, $n^\varepsilon_t := \mathbb{E}[Z^\varepsilon_t X^\varepsilon_t]$. Below, $C$ is a constant and $\rho$ a function with $\rho(\varepsilon) \to 0$ as $\varepsilon \downarrow 0$; both may change from line to line and depend on $(a, \tau, A)$, but not on $\varepsilon$, $t$. We write $o(\varepsilon)$ for a quantity bounded by $\varepsilon\rho(\varepsilon)$.

*We may assume* $\gamma = f = 0$. Indeed, $\gamma\,dV_t + c\,d\widetilde{V}_t = \gamma r_t\,dt + (\gamma + c)\,d\widetilde{V}_t$ and $\int_0^T f\,dV_t$ in (3.8) may be replaced by $\int_0^T f\,r_t\,dt$, so, with $\bar\lambda(i) := -\lambda_{ii}$, the substitution $(b, c, l, \gamma, f) \to (b + \bar\lambda\gamma,\, \gamma + c,\, l + \bar\lambda f,\, 0,\, 0)$ changes neither the problem nor (A1)–(A2), (5.13)–(5.16) and (5.19).

We next pass to the measure $\mathbb{P}^*$. Let $R^\varepsilon := Z^\varepsilon/Z^*$ and $h^\varepsilon_t := h(t, X^\varepsilon_t, m^\varepsilon_t, \alpha_t)$. By Itô's formula and (3.6),

$$dR^\varepsilon_t = R^\varepsilon_t\bigl(h^\varepsilon_t - h(t)\bigr)\,d\beta^*_t, \qquad R^\varepsilon_0 = 1. \tag{5.1}$$

For integrable $\mathcal{F}_t$-measurable $\eta$, $\mathbb{E}[\eta] = \mathbb{E}^*[(Z^*_t)^{-1}\eta]$ and $\mathbb{E}[Z^\varepsilon_t\eta] = \mathbb{E}^*[R^\varepsilon_t\eta]$. In particular $n^\varepsilon_t = \mathbb{E}^*[R^\varepsilon_t X^\varepsilon_t]$ and, by (3.9),

$$J(\mu^\varepsilon) = \mathbb{E}^*\Bigl[\int_0^T R^\varepsilon_t\, l^\varepsilon_t\,dt + R^\varepsilon_T\, g\bigl(X^\varepsilon_T, n^\varepsilon_T, \alpha_T\bigr)\Bigr], \qquad l^\varepsilon_t := \int_U l\bigl(t, X^\varepsilon_t, n^\varepsilon_t, \alpha_t, a'\bigr)\,\mu^\varepsilon_t(da'). \tag{5.2}$$

All processes below have moments of all orders (Proposition 3.3).

To define the variational processes, set

$$\delta b(t) := b(t,a) - \bar b(t), \qquad \delta\sigma(t;\theta) := \sigma(t,a) - \sigma(t;\theta), \qquad \delta l(t) := l(t,a) - \bar l(t),$$

define $\delta b_x(t)$, $\delta\sigma_x(t;\theta)$ likewise, and let $\delta\sigma(t)$ stand for $\theta \mapsto \delta\sigma(t;\theta)$. In integrals with respect to $\widetilde{V}$, $c_x(t), c_{\tilde x}(t), c_{xx}(t)$ are evaluated at $(X^*_{t-}, \alpha_{t-})$. The first- and second-order variations $X^1, X^2$ solve

$$\begin{aligned}
dX^1_t &= \bigl\{\bar b_x(t)X^1_t + \bar b_{\tilde x}(t)e^1_t + \delta b(t)I_\varepsilon(t)\bigr\}\,dt \\
&\quad + \int_0^1 \bigl\{\sigma_x(t;\theta)X^1_t + \sigma_{\tilde x}(t;\theta)e^1_t + \delta\sigma(t;\theta)I_\varepsilon(t)\bigr\}\,W(d\theta, dt) \\
&\quad + \bigl\{c_x(t)X^1_{t-} + c_{\tilde x}(t)e^1_t\bigr\}\,d\widetilde{V}_t, \qquad X^1_0 = 0,
\end{aligned} \tag{5.3}$$

$$\begin{aligned}
dX^2_t &= \bigl\{\bar b_x(t)X^2_t + \bar b_{\tilde x}(t)e^2_t + \tfrac12 \bar b_{xx}(t)(X^1_t)^2 + \delta b_x(t)X^1_t I_\varepsilon(t)\bigr\}\,dt \\
&\quad + \int_0^1 \bigl\{\sigma_x(t;\theta)X^2_t + \sigma_{\tilde x}(t;\theta)e^2_t + \tfrac12 \sigma_{xx}(t;\theta)(X^1_t)^2 + \delta\sigma_x(t;\theta)X^1_t I_\varepsilon(t)\bigr\}\,W(d\theta, dt) \\
&\quad + \bigl\{c_x(t)X^2_{t-} + c_{\tilde x}(t)e^2_t + \tfrac12 c_{xx}(t)(X^1_{t-})^2\bigr\}\,d\widetilde{V}_t, \qquad X^2_0 = 0,
\end{aligned} \tag{5.4}$$

where

$$e^1_t := \mathbb{E}[X^1_t] = \mathbb{E}^*\bigl[(Z^*_t)^{-1}X^1_t\bigr], \qquad e^2_t := \mathbb{E}[X^2_t] = \mathbb{E}^*\bigl[(Z^*_t)^{-1}X^2_t\bigr].$$

The corresponding variations of the density ratio $R^\varepsilon$ are

$$\begin{aligned}
\Gamma^1_t &:= \int_0^t \bigl\{h_x(s)X^1_s + h_{\tilde x}(s)e^1_s\bigr\}\,d\beta^*_s, \\
\Gamma^2_t &:= \int_0^t \bigl\{h_x(s)X^2_s + h_{\tilde x}(s)e^2_s + \tfrac12 h_{xx}(s)(X^1_s)^2 + h_x(s)\Gamma^1_s X^1_s\bigr\}\,d\beta^*_s.
\end{aligned} \tag{5.5}$$

$\|\cdot\|_{\mathcal{H}^2}$ is the norm of $L^2(\Omega \times [0,T], dt \otimes d\mathbb{P}^*)$.

**Lemma 5.1.** *For every $k \ge 1$ there is $C_k$ such that, for all $\varepsilon \in (0, T-\tau)$ (suprema over $t \in [0,T]$):*

(a) $\mathbb{E}^*\bigl[\sup_t |X^\varepsilon_t - X^*_t|^{2k} + \sup_t |X^1_t|^{2k} + \sup_t |R^\varepsilon_t - 1|^{2k} + \sup_t |\Gamma^1_t|^{2k}\bigr] \le C_k\varepsilon^k$.

(b) $\mathbb{E}^*\bigl[\sup_t |X^\varepsilon_t - X^*_t - X^1_t|^{2k} + \sup_t |X^2_t|^{2k} + \sup_t |R^\varepsilon_t - 1 - \Gamma^1_t|^{2k} + \sup_t |\Gamma^2_t|^{2k}\bigr] \le C_k\varepsilon^{2k}$.

(c) $\sup_t |e^1_t| \le \sqrt{\varepsilon}\,\rho(\varepsilon)$. *Moreover, for every compact $\mathcal{K} \subset \mathcal{H}^2$ there is $\rho_{\mathcal{K}}$ with $\rho_{\mathcal{K}}(\varepsilon) \to 0$ as $\varepsilon \downarrow 0$ such that*

$$\sup_{\Phi \in \mathcal{K}} \Bigl|\mathbb{E}^* \int_0^T \Phi_t X^1_t\,dt\Bigr| \le \sqrt{\varepsilon}\,\rho_{\mathcal{K}}(\varepsilon). \tag{5.6}$$

(d) $\mathbb{E}^*\big[\sup_t |X_t^\varepsilon - X_t^* - X_t^1 - X_t^2|^2 + \sup_t |R_t^\varepsilon - 1 - \Gamma_t^1 - \Gamma_t^2|^2\big] \le \varepsilon^2 \rho(\varepsilon)$.

*Proof.* For (a) and (b), the estimates of $X^\varepsilon - X^*$, $X^1$, $X^\varepsilon - X^* - X^1$, $X^2$ follow from the Burkholder–Davis–Gundy and Gronwall inequalities, with $|\mathbb{E}[\eta]| \le C(\mathbb{E}^*|\eta|^2)^{1/2}$ for the mean-field terms; the perturbation enters through terms bounded by $CI_\varepsilon$, which contribute $\varepsilon^{2k}$ in the drift and $\varepsilon^k$ in the diffusion [25, 10]. For $R^\varepsilon - 1$, $\Gamma^1$, $\Gamma^2$, use (5.1), (5.5) and $|h_t^\varepsilon - h(t)| \le C(|X_t^\varepsilon - X_t^*| + |m_t^\varepsilon - m_t^*|)$. Finally,

$$d\big(R_t^\varepsilon - 1 - \Gamma_t^1\big) = \Big\{(R_t^\varepsilon - 1)\big(h_t^\varepsilon - h(t)\big) + \big(h_t^\varepsilon - h(t) - h_x(t)X_t^1 - h_{\tilde{x}}(t)e_t^1\big)\Big\}\, d\beta_t^*,$$

with both terms of order $\varepsilon$ in $L^{2k}$.

To prove (c), let $\Phi \in \mathcal{H}^2$. By the martingale representation argument of Lemma 5.4 below, the linear BSDE

$$\begin{cases} d\eta_t = -\big\{\bar{b}_x(t)\eta_t + \langle \sigma_x(t), \pi_t\rangle + c_x(t)[\chi]_t + \Phi_t\big\}\, dt \\ \qquad\quad + \displaystyle\int_0^1 \pi_t(\theta)\, W(d\theta, dt) + \tilde{\pi}_t\, d\beta_t^* + \chi_t \bullet d\widetilde{N}_t, \\ \eta_T = 0 \end{cases} \tag{5.7}$$

has a unique solution $(\eta, \pi, \tilde{\pi}, \chi) \in \mathcal{S}^2 \times \mathcal{H}_W^2 \times \mathcal{H}^2 \times \mathcal{H}_N^2$, linear in $\Phi$, with

$$\mathbb{E}^*\Big[\sup_t |\eta_t|^2 + \int_0^T \big(\|\pi_t\|^2 + |[\chi]_t|^2\big)\, dt\Big] \le C\|\Phi\|_{\mathcal{H}^2}^2, \tag{5.8}$$

and vanishing on $(t, T]$ whenever $\Phi$ does. Itô's formula for $\eta_t X_t^1$, with (5.3), (5.7) (the terms linear in $X^1$ cancel), gives

$$\begin{aligned} \mathbb{E}^* \int_0^T \Phi_t X_t^1\, dt = \mathbb{E}^* \int_0^T \Big\{ & e_t^1\big(\bar{b}_{\tilde{x}}(t)\eta_t + \langle \sigma_{\tilde{x}}(t), \pi_t\rangle + c_{\tilde{x}}(t)[\chi]_t\big) \\ & + \big(\delta b(t)\eta_t + \langle \delta\sigma(t), \pi_t\rangle\big) I_\varepsilon(t)\Big\}\, dt. \end{aligned} \tag{5.9}$$

By (5.8) and Cauchy–Schwarz, if $\Phi$ vanishes on $(t, T]$,

$$\Big|\mathbb{E}^* \int_0^T \Phi_s X_s^1\, ds\Big| \le C\|\Phi\|_{\mathcal{H}^2}\Big\{\Big(\int_0^t |e_s^1|^2 ds\Big)^{1/2} + \varepsilon\Big\} + C\sqrt{\varepsilon}\,\Big(\mathbb{E}^* \int_\tau^{\tau+\varepsilon} \|\pi_s\|^2 ds\Big)^{1/2}. \tag{5.10}$$

Let $\mathcal{K} \subset \mathcal{H}^2$ be compact. $\Phi \mapsto \pi$ being linear and continuous, the set of corresponding $\pi$ is compact in $\mathcal{H}_W^2$, hence

$$\varpi_{\mathcal{K}}(\varepsilon) := \sup_{\Phi \in \mathcal{K}} \Big(\mathbb{E}^* \int_\tau^{\tau+\varepsilon} \|\pi_s\|^2 ds\Big)^{1/2} \longrightarrow 0 \qquad \text{as } \varepsilon \downarrow 0.$$

Taking $\mathbb{P}$-expectations in (5.3) (the stochastic integrals are $\mathbb{P}$-martingales),

$$e_t^1 = \int_0^t \Big\{\mathbb{E}^*\big[(Z_s^*)^{-1}\bar{b}_x(s)X_s^1\big] + \mathbb{E}[\bar{b}_{\tilde{x}}(s)]\, e_s^1 + \mathbb{E}[\delta b(s) I_\varepsilon(s)]\Big\}\, ds.$$

The functions $\Phi_s^{(t)} := \mathbf{1}_{[0,t]}(s)(Z_s^*)^{-1}\bar{b}_x(s)$, $t \in [0, T]$, form a compact set $\mathcal{K}_1 \subset \mathcal{H}^2$ ($t \mapsto \Phi^{(t)}$ is continuous). Applying (5.10) to $\Phi^{(t)}$,

$$|e_t^1|^2 \le C \int_0^t |e_s^1|^2 ds + C\big(\varepsilon^2 + \varepsilon\, \varpi_{\mathcal{K}_1}(\varepsilon)^2\big), \qquad 0 \le t \le T,$$

and Gronwall gives $\sup_t |e_t^1|^2 \le C\varepsilon\big(\varepsilon + \varpi_{\mathcal{K}_1}(\varepsilon)^2\big)$, the first assertion. Inserting it into (5.10) gives (5.6).

To prove (d), note that $\psi := X^\varepsilon - X^* - X^1 - X^2$ solves a linear equation like (5.3) whose free terms are second-order Taylor remainders. By (a), (b), the first part of (c) and the continuity of the second derivatives, their squared $L^2(dt \otimes d\mathbb{P}^*)$-norms are at most $\varepsilon^2\rho(\varepsilon)$, as in [12, Lemma 4.5] (with $W$-integrals in place of Brownian ones). Hence $\mathbb{E}^*[\sup_t |\psi_t|^2] \le \varepsilon^2\rho(\varepsilon)$. For the density ratio, a second-order Taylor expansion of $h$, the estimate for $\psi$ and (a)–(c) give

$$h_t^\varepsilon - h(t) = h_x(t)\big(X_t^1 + X_t^2\big) + h_{\tilde{x}}(t)\big(e_t^1 + e_t^2\big) + \tfrac{1}{2}h_{xx}(t)(X_t^1)^2 + \mathcal{E}_t^{0,\varepsilon}$$

with $\mathbb{E}^* \int_0^T |\mathcal{E}_t^{0,\varepsilon}|^2 dt \le \varepsilon^2 \rho(\varepsilon)$, and, by (5.1) and (5.5),

$$d\big(R_t^\varepsilon - 1 - \Gamma_t^1 - \Gamma_t^2\big) = \Big\{ \mathcal{E}_t^{0,\varepsilon} + \Gamma_t^1 \big(h_t^\varepsilon - h(t) - h_x(t) X_t^1\big) + \big(R_t^\varepsilon - 1 - \Gamma_t^1\big)\big(h_t^\varepsilon - h(t)\big) \Big\} \, d\beta_t^*.$$

By (a)–(c), $\Gamma_t^1$ is of order $\sqrt{\varepsilon}$; $h_t^\varepsilon - h(t) - h_x(t) X_t^1$ is the sum of $h_{\tilde{x}}(t) e_t^1$, bounded by $\sqrt{\varepsilon}\rho(\varepsilon)$, and a term of order $\varepsilon$; the last product is of order $\varepsilon^{3/2}$. The second estimate in (d) follows. $\square$

## 5.3. Expansion of the cost functional.

The mean-field argument of the cost is the expectation of the state under the physical measure, so its variation involves the density ratio. Let

$$N_t := \mathbb{E}^*\big[X_t^1 + X_t^2 + (\Gamma_t^1 + \Gamma_t^2) X_t^* + \Gamma_t^1 X_t^1\big], \qquad 0 \le t \le T. \tag{5.11}$$

**Lemma 5.2.** $\sup_t |n_t^\varepsilon - n_t^* - N_t| \le \varepsilon\rho(\varepsilon)$ *and* $\sup_t |N_t| \le \sqrt{\varepsilon}\,\rho(\varepsilon)$.

*Proof.* Since $n_t^\varepsilon - n_t^* = \mathbb{E}^*[R_t^\varepsilon X_t^\varepsilon - X_t^*]$, the first bound follows from Lemma 5.1 and the identity

$$\begin{aligned} R_t^\varepsilon X_t^\varepsilon - X_t^* = {}& X_t^1 + X_t^2 + (\Gamma_t^1 + \Gamma_t^2) X_t^* + \Gamma_t^1 X_t^1 + \big(X_t^\varepsilon - X_t^* - X_t^1 - X_t^2\big) \\ & + \big(R_t^\varepsilon - 1 - \Gamma_t^1 - \Gamma_t^2\big) X_t^* + \big(R_t^\varepsilon - 1 - \Gamma_t^1\big)\big(X_t^\varepsilon - X_t^*\big) + \Gamma_t^1 \big(X_t^\varepsilon - X_t^* - X_t^1\big). \end{aligned}$$

By Lemma 5.1(a),(b), $|\mathbb{E}^*[X_t^2 + \Gamma_t^2 X_t^* + \Gamma_t^1 X_t^1]| \le C\varepsilon$; it remains to bound $\mathbb{E}^*[X_t^1]$ and $\mathbb{E}^*[\Gamma_t^1 X_t^*]$ by $\sqrt{\varepsilon}\rho(\varepsilon)$, uniformly in $t$.

To bound $\mathbb{E}^*[X_t^1]$, note that, taking $\mathbb{P}^*$-expectations in (5.3),

$$\mathbb{E}^*[X_t^1] = \mathbb{E}^* \int_0^t \bar{b}_x(s) X_s^1 \, ds + \int_0^t \big\{ \mathbb{E}^*[\bar{b}_{\tilde{x}}(s)] \, e_s^1 + \mathbb{E}^*[\delta b(s) I_\varepsilon(s)] \big\} \, ds,$$

and Lemma 5.1(c) applies with the compact set $\{\mathbf{1}_{[0,t]} \bar{b}_x : t \in [0,T]\}$.

To bound $\mathbb{E}^*[\Gamma_t^1 X_t^*]$, note that $\Gamma^1$ is driven by $\beta^*$ and $X^*$ by $W$ and $\widetilde{V}$, so they have no covariation and

$$\mathbb{E}^*[\Gamma_t^1 X_t^*] = \mathbb{E}^* \int_0^t \bar{b}(s) \Gamma_s^1 \, ds = \mathbb{E}^*\Big[\Gamma_t^1 \int_0^t \bar{b}(s) \, ds\Big].$$

Let $\tilde{v}^{(t)} \in \mathcal{H}^2$ be the integrand of $\beta^*$ in the martingale representation of the bounded $\mathcal{F}_t$-measurable variable $\int_0^t \bar{b}(s) \, ds$, extended by zero to $(t, T]$. By (5.5),

$$\mathbb{E}^*[\Gamma_t^1 X_t^*] = \mathbb{E}^* \int_0^T \tilde{v}_s^{(t)} \big\{ h_x(s) X_s^1 + h_{\tilde{x}}(s) e_s^1 \big\} \, ds.$$

Since $\|\tilde{v}^{(t)} - \tilde{v}^{(t')}\|_{\mathcal{H}^2} \le C|t - t'|$, the set $\{\tilde{v}^{(t)} h_x : t \in [0,T]\}$ is compact in $\mathcal{H}^2$, and Lemma 5.1(c) applies again. $\square$

Set

$$\begin{aligned} \mathfrak{l}_0(t) &:= \bar{l}(t) + X_t^* \, \mathbb{E}^*[\bar{l}_{\tilde{x}}(t)], & \qquad \mathfrak{l}_x(t) &:= \bar{l}_x(t) + \mathbb{E}^*[\bar{l}_{\tilde{x}}(t)], \\ \mathfrak{g}_0 &:= g(T) + X_T^* \, \mathbb{E}^*[g_{\tilde{x}}(T)], & \qquad \mathfrak{g}_x &:= g_x(T) + \mathbb{E}^*[g_{\tilde{x}}(T)]. \end{aligned}$$

**Lemma 5.3.** *As* $\varepsilon \downarrow 0$,

$$\begin{aligned} J(\mu^\varepsilon) - J(\mu^*) = \mathbb{E}^*\Big[ & \int_0^T \Big\{ \delta l(t) I_\varepsilon(t) + \mathfrak{l}_x(t)\big(X_t^1 + X_t^2\big) + \mathfrak{l}_0(t)\big(\Gamma_t^1 + \Gamma_t^2\big) \\ & \qquad + \mathfrak{l}_x(t) \Gamma_t^1 X_t^1 + \tfrac{1}{2} \bar{l}_{xx}(t) (X_t^1)^2 \Big\} \, dt \\ & + \mathfrak{g}_x\big(X_T^1 + X_T^2\big) + \mathfrak{g}_0\big(\Gamma_T^1 + \Gamma_T^2\big) + \mathfrak{g}_x \Gamma_T^1 X_T^1 + \tfrac{1}{2} g_{xx}(T) (X_T^1)^2 \Big] + o(\varepsilon). \end{aligned} \tag{5.12}$$

*Proof.* A second-order Taylor expansion of $l$ in $(x, \tilde{x})$, Lemma 5.1 and Lemma 5.2 give

$$l_t^\varepsilon - \bar{l}(t) = \delta l(t) I_\varepsilon(t) + \bar{l}_x(t)\big(X_t^1 + X_t^2\big) + \bar{l}_{\tilde{x}}(t) N_t + \tfrac{1}{2} \bar{l}_{xx}(t) (X_t^1)^2 + \mathcal{E}_t^{1,\varepsilon}$$

with $\mathbb{E}^* \int_0^T |\mathcal{E}_t^{1,\varepsilon}| \, dt = o(\varepsilon)$. Indeed, as $|n_t^\varepsilon - n_t^*| \le \sqrt{\varepsilon}\rho(\varepsilon)$, the products of $n_t^\varepsilon - n_t^*$ with itself or with $X_t^\varepsilon - X_t^*$ are $o(\varepsilon)$; the terms with $I_\varepsilon$ times $X_t^\varepsilon - X_t^*$ or $n_t^\varepsilon - n_t^*$ are $O(\varepsilon^{3/2})$; and the Taylor

remainder is $o(\varepsilon)$ by dominated convergence. Writing $R_t^\varepsilon l_t^\varepsilon - \bar{l}(t) = (l_t^\varepsilon - \bar{l}(t)) + (R_t^\varepsilon - 1)(l_t^\varepsilon - \bar{l}(t)) + (R_t^\varepsilon - 1)\bar{l}(t)$ and using Lemma 5.1 again,

$$
\begin{aligned}
R_t^\varepsilon l_t^\varepsilon - \bar{l}(t) = {} & \delta l(t) I_\varepsilon(t) + \bar{l}_x(t)\big(X_t^1 + X_t^2\big) + \bar{l}_{\tilde{x}}(t) N_t + \tfrac{1}{2}\bar{l}_{xx}(t)(X_t^1)^2 \\
& + \bar{l}_x(t)\Gamma_t^1 X_t^1 + \bar{l}(t)\big(\Gamma_t^1 + \Gamma_t^2\big) + \mathcal{E}_t^{2,\varepsilon},
\end{aligned}
$$

with $\mathbb{E}^* \int_0^T |\mathcal{E}_t^{2,\varepsilon}|\, dt = o(\varepsilon)$. $N_t$ being deterministic, (5.11) gives

$$
\mathbb{E}^*\big[\bar{l}_{\tilde{x}}(t) N_t\big] = \mathbb{E}^*\Big[\mathbb{E}^*[\bar{l}_{\tilde{x}}(t)]\big(X_t^1 + X_t^2 + (\Gamma_t^1 + \Gamma_t^2)X_t^* + \Gamma_t^1 X_t^1\big)\Big].
$$

Collecting terms yields the running-cost part of (5.12). The terminal term $R_T^\varepsilon g(X_T^\varepsilon, n_T^\varepsilon, \alpha_T) - g(T)$ is treated in the same way, and (5.12) follows from (5.2). $\square$

## 5.4. **Adjoint equations.**

The four adjoint systems below are BSDEs under $\mathbb{P}^*$, modelled on (5.1)–(5.4) of [12]: (5.13) is associated with the density process, (5.14)–(5.15) are of first order and (5.16) is of second order.

$$
\begin{aligned}
dz_t = {} & -\Big\{\bar{l}(t) + f(t) r_t + X_t^*\big(\mathbb{E}^*[\bar{l}_{\tilde{x}}(t)] + \mathbb{E}^*[f_{\tilde{x}}(t) r_t]\big)\Big\}\, dt \\
& + \int_0^1 z_{1,t}(\theta)\, W(d\theta, dt) + z_{2,t}\, d\beta_t^* + \varsigma_t \bullet d\widetilde{N}_t, \\
z_T = {} & g(T) + X_T^*\, \mathbb{E}^*[g_{\tilde{x}}(T)],
\end{aligned}
\tag{5.13}
$$

$$
\begin{aligned}
d\xi_t = {} & -\Big\{\bar{b}_x(t)\xi_t + \langle \sigma_x(t), \zeta_t \rangle + h_x(t) z_{2,t} + \bar{l}_x(t) + \mathbb{E}^*[\bar{l}_{\tilde{x}}(t)] + \gamma_x(t) r_t \xi_t \\
& \qquad + \big(\gamma_x(t) + c_x(t)\big)[\vartheta]_t + f_x(t) r_t + \mathbb{E}^*[f_{\tilde{x}}(t) r_t]\Big\}\, dt \\
& + \int_0^1 \zeta_t(\theta)\, W(d\theta, dt) + \tilde{\zeta}_t\, d\beta_t^* + \vartheta_t \bullet d\widetilde{N}_t, \\
\xi_T = {} & g_x(T) + \mathbb{E}^*[g_{\tilde{x}}(T)],
\end{aligned}
\tag{5.14}
$$

$$
\begin{aligned}
dp_t = {} & -\Big\{\bar{b}_x(t) p_t + \langle \sigma_x(t), q_t \rangle + h_x(t) z_{2,t} + \bar{l}_x(t) + \mathbb{E}^*[\bar{l}_{\tilde{x}}(t)] + \gamma_x(t) r_t p_t \\
& \qquad + \big(\gamma_x(t) + c_x(t)\big)[k]_t + f_x(t) r_t + \mathbb{E}^*[f_{\tilde{x}}(t) r_t] \\
& \qquad + (Z_t^*)^{-1} \mathbb{E}^*\Big[\bar{b}_{\tilde{x}}(t) p_t + \langle \sigma_{\tilde{x}}(t), q_t \rangle + h_{\tilde{x}}(t) z_{2,t} + \gamma_{\tilde{x}}(t) r_t p_t \\
& \qquad\qquad\qquad + \big(\gamma_{\tilde{x}}(t) + c_{\tilde{x}}(t)\big)[k]_t\Big]\Big\}\, dt \\
& + \int_0^1 q_t(\theta)\, W(d\theta, dt) + \tilde{q}_t\, d\beta_t^* + k_t \bullet d\widetilde{N}_t, \\
p_T = {} & g_x(T) + \mathbb{E}^*[g_{\tilde{x}}(T)],
\end{aligned}
\tag{5.15}
$$

$$
\begin{aligned}
dP_t = {} & -\Big\{2\bar{b}_x(t) P_t + \|\sigma_x(t)\|^2 P_t + 2\langle \sigma_x(t), Q_t \rangle + \bar{b}_{xx}(t) p_t + \langle \sigma_{xx}(t), q_t \rangle + h_{xx}(t) z_{2,t} \\
& \qquad + 2h_x(t)\tilde{\zeta}_t + \bar{l}_{xx}(t) + \big[2\gamma_x(t) + (\gamma_x(t) + c_x(t))^2\big] r_t P_t \\
& \qquad + \big[2(\gamma_x(t) + c_x(t)) + (\gamma_x(t) + c_x(t))^2\big][K]_t \\
& \qquad + \gamma_{xx}(t) r_t p_t + \big(\gamma_{xx}(t) + c_{xx}(t)\big)[k]_t + f_{xx}(t) r_t\Big\}\, dt \\
& + \int_0^1 Q_t(\theta)\, W(d\theta, dt) + \widetilde{Q}_t\, d\beta_t^* + K_t \bullet d\widetilde{N}_t, \\
P_T = {} & g_{xx}(T).
\end{aligned}
\tag{5.16}
$$

The factor $(Z_t^*)^{-1}$ in (5.15) arises because the mean-field terms of the state and observation equations are expectations under $\mathbb{P}$: $\mathbb{E}[\eta] = \mathbb{E}^*[(Z_t^*)^{-1}\eta]$ for integrable $\mathcal{F}_t$-measurable $\eta$.

**Lemma 5.4.** *Under (A1)–(A2), each of (5.13)–(5.16) has a unique solution in $\mathcal{S}^2 \times \mathcal{H}^2_W \times \mathcal{H}^2 \times \mathcal{H}^2_N$, denoted by $(z, z_1, z_2, \varsigma)$, $(\xi, \zeta, \tilde{\zeta}, \vartheta)$, $(p, q, \tilde{q}, k)$ and $(P, Q, \widetilde{Q}, K)$, respectively.*

*Proof.* $\mathbb{F}$ being generated by the independent $W$, $Y$, $\alpha$, every square-integrable $\mathbb{F}$-martingale under $\mathbb{P}$ is a constant plus stochastic integrals with respect to $W$, $Y$ and the $\widetilde{N}^{ij}$ (see, e.g., [27, 24]); this is preserved under the change of measure, with $\beta^*$ in place of $Y$. The equations are solved successively: (5.13) by martingale representation (its driver is free of the unknowns); (5.14) and (5.16) are linear with bounded coefficients and free terms in $\mathcal{H}^2$ [27]; (5.15) is in addition of mean-field type, and since $\sup_t \mathbb{E}^*[(Z_t^*)^{-2}] < \infty$ its driver is Lipschitz in the norm of $L^2(\mathbb{P}^*)$, so the fixed-point argument of [9] applies. □

*Remark* 5.5. Systems (5.13), (5.15), (5.16) correspond to (5.1), (5.3), (5.4) of [12]. Equation (5.14) differs from [12, (5.2)] by the terms $\mathbb{E}^*[\bar{l}_{\tilde{x}}(t)]$, $\mathbb{E}^*[f_{\tilde{x}}(t) r_t]$, $\mathbb{E}^*[g_{\tilde{x}}(T)]$, which vanish if $l, f, g$ do not depend on $\tilde{x}$. They come from $\mathbb{E}^*[\Gamma_t^1 X_t^1]$ in (5.11), which is of order $\varepsilon$, not $o(\varepsilon)$: the bound $|\mathbb{E}[Z_{1,s} b_x(s) X_{1,s}]| \le C|\mathbb{E}[Z_{1,s} X_{1,s}]|$ used in [12, (4.20)] needs $b_x(s)$ deterministic. Also, (5.14) is (5.15) without its last bracket, so $(\xi, \zeta, \tilde{\zeta}, \vartheta) = (p, q, \tilde{q}, k)$ if $b, \sigma, h, \gamma, c$ do not depend on $\tilde{x}$, as in [21].

## 5.5. Main result.

For $t \in [0, T]$ and $a \in U$ define the Hamiltonian along the optimal trajectory and its relaxed counterpart,

$$\mathcal{H}(t, a) := p_t\, b(t, a) + \bar{q}_t\, \sigma(t, a) + l(t, a), \qquad \bar{q}_t := \int_0^1 q_t(\theta)\, d\theta, \tag{5.17}$$

$$\bar{\mathcal{H}}(t) := p_t\, \bar{b}(t) + \langle q_t, \sigma(t) \rangle + \bar{l}(t). \tag{5.18}$$

As in [12], one may add $z_{2,t} h(t)$ to both; $h$ being control-free, their difference is unchanged.

**Theorem 5.6** (Relaxed stochastic maximum principle)**.** *Assume (A1)–(A2), let $\mu^* \in \mathcal{R}$ be optimal for* (R)*, and let $(z, z_1, z_2, \varsigma)$, $(\xi, \zeta, \tilde{\zeta}, \vartheta)$, $(p, q, \tilde{q}, k)$, $(P, Q, \widetilde{Q}, K)$ solve (5.13)–(5.16). Then, for every $a \in U$,*

$$\mathbb{E}^*\left[ \mathcal{H}(t, a) - \bar{\mathcal{H}}(t) + \frac{1}{2} P_t \int_U \left| \sigma(t, a) - \sigma(t, a') \right|^2 \mu_t^*(da') \;\middle|\; \mathcal{F}_t^Y \right] \ge 0 \tag{5.19}$$

*for almost every $t \in [0, T]$, $\mathbb{P}$-almost surely.*

*Proof.* We eliminate the variational processes from (5.12) by means of the adjoint equations. With $\gamma = f = 0$, $\mathfrak{l}_0$ is the driver of (5.13), $\mathfrak{g}_0 = z_T$ and $\mathfrak{g}_x = p_T = \xi_T$. All stochastic integrals below are true $\mathbb{P}^*$-martingales (Lemmas 5.4 and 5.1).

We first apply Itô's formula to $z_t(\Gamma_t^1 + \Gamma_t^2)$. By (5.13) and (5.5), the only covariation is between the $\beta^*$-integrals:

$$\begin{aligned}
&\mathbb{E}^*\left[ \int_0^T \mathfrak{l}_0(t) \left( \Gamma_t^1 + \Gamma_t^2 \right) dt + \mathfrak{g}_0 \left( \Gamma_T^1 + \Gamma_T^2 \right) \right] \\
&\quad = \mathbb{E}^* \int_0^T z_{2,t} \left\{ h_x(t) \left( X_t^1 + X_t^2 \right) + h_{\tilde{x}}(t) \left( e_t^1 + e_t^2 \right) + \tfrac{1}{2} h_{xx}(t) (X_t^1)^2 + h_x(t) \Gamma_t^1 X_t^1 \right\} dt.
\end{aligned} \tag{5.20}$$

Next, we apply Itô's formula to $p_t(X_t^1 + X_t^2)$, with (5.15), (5.3), (5.4). The terms $\bar{b}_x p$, $\langle \sigma_x, q \rangle$, $c_x[k]$ of (5.15) cancel those linear in $X^1 + X^2$; the mean-field terms of (5.3), (5.4) contribute $(e_t^1 + e_t^2)\, \mathbb{E}^*[\bar{b}_{\tilde{x}}(t) p_t + \langle \sigma_{\tilde{x}}(t), q_t \rangle + c_{\tilde{x}}(t)[k]_t]$, the last bracket of the driver of (5.15) contributes

$$-\mathbb{E}^*\left[ (Z_t^*)^{-1} (X_t^1 + X_t^2) \right] \mathbb{E}^*\left[ \bar{b}_{\tilde{x}}(t) p_t + \langle \sigma_{\tilde{x}}(t), q_t \rangle + h_{\tilde{x}}(t) z_{2,t} + c_{\tilde{x}}(t)[k]_t \right],$$

and $\mathbb{E}^*[(Z_t^*)^{-1}(X_t^1 + X_t^2)] = e_t^1 + e_t^2$. By Lemma 5.1(a) and Cauchy–Schwarz,

$$\mathbb{E}^* \int_0^T \left| p_t\, \delta b_x(t) + \langle q_t, \delta \sigma_x(t) \rangle \right| \left| X_t^1 \right| I_\varepsilon(t)\, dt \le C \varepsilon^{3/2} + C \varepsilon \left( \mathbb{E}^* \int_\tau^{\tau + \varepsilon} \| q_t \|^2 dt \right)^{1/2} = o(\varepsilon).$$

Consequently,

$$
\begin{aligned}
&\mathbb{E}^*\Big[\int_0^T \mathfrak{l}_x(t)\big(X_t^1+X_t^2\big)\,dt+\mathfrak{g}_x\big(X_T^1+X_T^2\big)\Big] \\
&\quad=\mathbb{E}^*\int_0^T\Big\{\big(p_t\,\delta b(t)+\langle q_t,\delta\sigma(t)\rangle\big)I_\varepsilon(t)-z_{2,t}\big[h_x(t)\big(X_t^1+X_t^2\big)+h_{\tilde{x}}(t)\big(e_t^1+e_t^2\big)\big] \\
&\qquad\quad+\tfrac{1}{2}\big(\bar{b}_{xx}(t)p_t+\langle\sigma_{xx}(t),q_t\rangle+c_{xx}(t)[k]_t\big)(X_t^1)^2\Big\}\,dt+o(\varepsilon).
\end{aligned}
\tag{5.21}
$$

We then apply Itô's formula to $\xi_t\Gamma_t^1X_t^1$. Here $\Gamma^1$ is driven by $\beta^*$ and $X^1$ by $W$ and $\widetilde{V}$; they have no covariation, so

$$
d\big(\Gamma_t^1X_t^1\big)=\Gamma_t^1\,dX_t^1+X_t^1\big\{h_x(t)X_t^1+h_{\tilde{x}}(t)e_t^1\big\}\,d\beta_t^*.
$$

The terms $\bar{b}_x\xi$, $\langle\sigma_x,\zeta\rangle$, $c_x[\vartheta]$ of the driver of (5.14) cancel the terms linear in $\Gamma^1X^1$; the covariation of the $\beta^*$-integrals produces $\tilde{\zeta}_th_x(t)(X_t^1)^2$; every remaining term contains $e_t^1$, or $I_\varepsilon(t)$ together with $\Gamma_t^1$, and is $o(\varepsilon)$ by Lemma 5.1(a),(c); for instance,

$$
\mathbb{E}^*\int_0^T|\Gamma_t^1|\,\big|\langle\zeta_t,\delta\sigma(t)\rangle\big|\,I_\varepsilon(t)\,dt\le C\Big(\mathbb{E}^*\sup_t|\Gamma_t^1|^2\Big)^{1/2}\varepsilon^{1/2}\Big(\mathbb{E}^*\int_\tau^{\tau+\varepsilon}\|\zeta_t\|^2dt\Big)^{1/2}=o(\varepsilon).
$$

Since the driver of (5.14) contains $h_xz_2+\mathfrak{l}_x$ and $\xi_T=\mathfrak{g}_x$,

$$
\mathbb{E}^*\Big[\int_0^T\mathfrak{l}_x(t)\Gamma_t^1X_t^1\,dt+\mathfrak{g}_x\Gamma_T^1X_T^1\Big]=\mathbb{E}^*\int_0^T\Big\{h_x(t)\tilde{\zeta}_t(X_t^1)^2-z_{2,t}h_x(t)\Gamma_t^1X_t^1\Big\}\,dt+o(\varepsilon). \tag{5.22}
$$

Adding (5.20)–(5.22), the terms with $z_2$ that are linear in $X^1+X^2$, in $e^1+e^2$ or in $\Gamma^1X^1$ cancel, and (5.12) becomes

$$
\begin{aligned}
J(\mu^\varepsilon)-J(\mu^*)&=\mathbb{E}^*\int_0^T\big(\delta l(t)+p_t\,\delta b(t)+\langle q_t,\delta\sigma(t)\rangle\big)I_\varepsilon(t)\,dt \\
&\quad+\frac{1}{2}\,\mathbb{E}^*\Big[\int_0^T\mathcal{G}_t\,(X_t^1)^2\,dt+g_{xx}(T)(X_T^1)^2\Big]+o(\varepsilon),
\end{aligned}
\tag{5.23}
$$

$$
\mathcal{G}_t:=\bar{b}_{xx}(t)p_t+\langle\sigma_{xx}(t),q_t\rangle+c_{xx}(t)[k]_t+h_{xx}(t)z_{2,t}+2h_x(t)\tilde{\zeta}_t+\bar{l}_{xx}(t).
$$

It remains to treat the quadratic term, by Itô's formula for $P_t(X_t^1)^2$. By (5.3),

$$
\begin{aligned}
d(X_t^1)^2&=\Big\{2X_t^1\big(\bar{b}_x(t)X_t^1+\bar{b}_{\tilde{x}}(t)e_t^1+\delta b(t)I_\varepsilon(t)\big)+\big\|\sigma_x(t)X_t^1+\sigma_{\tilde{x}}(t)e_t^1+\delta\sigma(t)I_\varepsilon(t)\big\|^2 \\
&\quad+\big(c_x(t)X_t^1+c_{\tilde{x}}(t)e_t^1\big)^2r_t\Big\}\,dt+dM_t,
\end{aligned}
$$

with $M$ a martingale whose $W$-integrand and jumps are read off from (5.3). In Itô's formula for $P_t(X_t^1)^2$ with (5.16), the terms of the driver containing $P$, $Q$ or $K$ cancel the terms quadratic in $X^1$; $P_t\|\delta\sigma(t)\|^2I_\varepsilon(t)$ remains; every other term contains $e_t^1$ or $X_t^1I_\varepsilon(t)$ and is $o(\varepsilon)$ by Lemma 5.1(a),(c), as in the proof of (5.22). The rest of the driver of (5.16) being $\mathcal{G}_t$, and $P_T=g_{xx}(T)$,

$$
\mathbb{E}^*\Big[\int_0^T\mathcal{G}_t\,(X_t^1)^2\,dt+g_{xx}(T)(X_T^1)^2\Big]=\mathbb{E}^*\int_0^TP_t\,\|\delta\sigma(t)\|^2I_\varepsilon(t)\,dt+o(\varepsilon). \tag{5.24}
$$

Finally, by (5.23) and (5.24),

$$
\begin{gathered}
J(\mu^\varepsilon)-J(\mu^*)=\mathbb{E}^*\Big[\mathbf{1}_A\int_\tau^{\tau+\varepsilon}\Theta_t^a\,dt\Big]+o(\varepsilon)\qquad\text{as }\varepsilon\downarrow0, \\
\Theta_t^a:=\delta l(t)+p_t\,\delta b(t)+\langle q_t,\delta\sigma(t)\rangle+\tfrac{1}{2}P_t\,\|\delta\sigma(t)\|^2.
\end{gathered}
\tag{5.25}
$$

By (Q2),

$$
\langle q_t,\delta\sigma(t)\rangle=\bar{q}_t\,\sigma(t,a)-\langle q_t,\sigma(t)\rangle,\qquad\|\delta\sigma(t)\|^2=\int_U\big|\sigma(t,a)-\sigma(t,a')\big|^2\mu_t^*(da'),
$$

so $\Theta_t^a$ is exactly the variable inside the conditional expectation in (5.19); it is $dt\otimes d\mathbb{P}^*$-integrable by Lemma 5.4.

Fix $a \in U$, $s \in [0, T)$ and $A \in \mathcal{F}_s^Y$. By optimality, (5.25) at every $\tau \in [s, T)$ and the Lebesgue differentiation theorem,

$$\mathbb{E}^*[\mathbf{1}_A \Theta_\tau^a] = \lim_{\varepsilon \downarrow 0} \frac{1}{\varepsilon} \, \mathbb{E}^*\Big[\mathbf{1}_A \int_\tau^{\tau+\varepsilon} \Theta_t^a \, dt\Big] \geq 0 \qquad \text{for a.e. } \tau \in (s, T).$$

Taking $s$ rational and $A$ in a countable algebra generating $\mathcal{F}_s^Y$, we obtain, outside one null set of $\tau$ and by approximation, $\mathbb{E}^*[\mathbf{1}_A \Theta_\tau^a] \geq 0$ for all $A \in \sigma\big(\bigcup_{s<\tau} \mathcal{F}_s^Y\big)$, which is $\mathcal{F}_\tau^Y$ up to null sets ($Y$ is continuous and $\alpha$ has no fixed jump times). Hence $\mathbb{E}^*[\Theta_\tau^a \mid \mathcal{F}_\tau^Y] \geq 0$ for a.e. $\tau$, which is (5.19). $\square$

*Remark* 5.7. (i) If $\mu^* = \delta_{\hat{u}}$ with $\hat{u} \in \mathcal{U}_{\mathrm{ad}}$, then $\kappa_t^* \equiv \hat{u}_t$, the adjoint processes do not depend on $\theta$, and (5.19) reads

$$\mathbb{E}^*\big[\mathcal{H}(t, a) - \mathcal{H}(t, \hat{u}_t) + \tfrac{1}{2} P_t |\sigma(t, a) - \sigma(t, \hat{u}_t)|^2 \,\big|\, \mathcal{F}_t^Y\big] \geq 0,$$

the maximum principle of [12, Theorem 5.1] for control-independent $h, \gamma, c, f$ (with the adjoint equations of Remark 5.5).

(ii) If $\sigma$ does not depend on $a$, then $\bar{q}_t \, \sigma(t, a) = \langle q_t, \sigma(t) \rangle$, the second-order term vanishes, and (5.19) reduces to $\mathbb{E}^*\big[p_t(b(t, a) - \bar{b}(t)) + l(t, a) - \bar{l}(t) \mid \mathcal{F}_t^Y\big] \geq 0$.

## 6. An example

In the following example the strict problem has no optimal control, the relaxed problem has a unique one, and everything is explicit. Let $U = \{-1, 1\}$, let $\ell_1, \ldots, \ell_d > 0$, $c_0 \geq 0$ be constants, and

$$b(t, x, \tilde{x}, i, a) = a, \qquad \sigma(t, x, \tilde{x}, i, a) = a, \qquad l(t, x, \tilde{x}, i, a) = \ell_i \, x^2 + c_0 \, \tilde{x}^2,$$

$\gamma = c = h = f = 0$, $g = 0$, $x_0 = 0$. Then (A1)–(A3) hold. Since $h = 0$, $Z^\mu \equiv 1$ and $\mathbb{P}^\mu = \mathbb{P}$: the observation carries no information on the state (a degenerate case, chosen to obtain closed formulas). For $\mu \in \mathcal{R}$,

$$X_t^\mu = A_t^\mu + \int_0^t \!\! \int_0^1 \kappa_s^\mu(\theta) \, W(d\theta, ds), \qquad A_t^\mu := \int_0^t \!\! \int_U a \, \mu_s(da) \, ds,$$

$$J(\mu) = \mathbb{E} \int_0^T \ell_{\alpha_t} |X_t^\mu|^2 \, dt + c_0 \int_0^T \big(\mathbb{E}[X_t^\mu]\big)^2 dt.$$

For $i \in \mathcal{I}$, $t \in [0, T]$ let

$$\phi_i(t) := \mathbb{E}\Big[\int_t^T \ell_{\alpha_s} \, ds \,\Big|\, \alpha_t = i\Big],$$

so that $\phi_i(t) > 0$ for $t < T$ and $(\phi_i)_{i \in \mathcal{I}}$ solves

$$\phi_i'(t) + \ell_i + \sum_{j \in \mathcal{I}} \lambda_{ij} \phi_j(t) = 0, \qquad \phi_i(T) = 0, \qquad i \in \mathcal{I}. \tag{6.1}$$

**Proposition 6.1.** *Let $J_* := \mathbb{E} \int_0^T t \, \ell_{\alpha_t} \, dt$ and $\mu_t^* := \frac{1}{2}(\delta_{-1} + \delta_1)$ for all $t \in [0, T]$.*

(i) *For every $\mu \in \mathcal{R}$,*

$$J(\mu) = J_* + \mathbb{E} \int_0^T \ell_{\alpha_t} |A_t^\mu|^2 \, dt + c_0 \int_0^T \big(\mathbb{E}[A_t^\mu]\big)^2 dt. \tag{6.2}$$

(ii) *$\mu^*$ is optimal for* (R)*, $J(\mu^*) = J_*$, and it is the only optimal relaxed control, up to $dt \otimes d\mathbb{P}$-null sets.*

(iii) *$\inf_{u \in \mathcal{U}_{\mathrm{ad}}} J(u) = J_*$, but $J(u) > J_*$ for every $u \in \mathcal{U}_{\mathrm{ad}}$:* (S) *has no optimal control.*

(iv) *Along $\mu^*$, the solutions of* (5.15) *and* (5.16) *are given by*

$$p_t = 2\phi_{\alpha_t}(t) X_t^*, \qquad q_t(\theta) = 2\phi_{\alpha_t}(t) \kappa_t^*(\theta), \qquad P_t = 2\phi_{\alpha_t}(t),$$

*and, for $a \in U$, the variable inside the conditional expectation in* (5.19) *equals $2a \, \phi_{\alpha_t}(t) X_t^*$. Consequently* (5.19) *holds, with equality.*

*Proof.* (i) Let $N_t^\mu := X_t^\mu - A_t^\mu$. Since $A^\mu$ and $\kappa^\mu$ are $\sigma(Y,\alpha)$-measurable, $W$ is independent of $\sigma(Y,\alpha)$ and $|\kappa_s^\mu(\theta)| = 1$, the variable $N_t^\mu$ is, conditionally on $\sigma(Y,\alpha)$, centred with variance $\int_0^t\!\int_0^1 |\kappa_s^\mu(\theta)|^2 d\theta\, ds = t$, and

$$\mathbb{E}\big[|X_t^\mu|^2 \mid \sigma(Y,\alpha)\big] = |A_t^\mu|^2 + t, \qquad \mathbb{E}[X_t^\mu] = \mathbb{E}[A_t^\mu].$$

Multiply the first identity by $\ell_{\alpha_t}$, take expectations and integrate in $t$.

(ii) By (6.2), $J(\mu) \geq J_*$, with equality if and only if $A_t^\mu = 0$ for all $t$ a.s. (as $\ell_i > 0$), i.e. $\int_U a\, \mu_t(da) = 0$, i.e. $\mu_t = \frac{1}{2}(\delta_{-1} + \delta_1)$, for a.e. $t$, a.s.

(iii) For $u \in \mathcal{U}_{\mathrm{ad}}$, $A_t^u = \int_0^t u_s\, ds$ with $|u_s| = 1$, so $A^u \not\equiv 0$ and $J(u) > J_*$; and $\inf_{\mathcal{U}_{\mathrm{ad}}} J = \inf_{\mathcal{R}} J = J_*$ by Theorem 4.5.

(iv) Here $\kappa_t^*(\theta) = -1$ on $(0, \frac{1}{2}]$ and $= 1$ on $(\frac{1}{2}, 1]$, so $X_t^* = \int_0^t\!\int_0^1 \kappa_s^*(\theta)\, W(d\theta, ds)$ is a Brownian motion independent of $(Y,\alpha)$, and $m_t^* = n_t^* = 0$. Since $b, \sigma$ do not depend on $(x, \tilde{x})$, $h = \gamma = c = f = g = 0$, $\bar{l}_x(t) = 2\ell_{\alpha_t} X_t^*$, $\mathbb{E}^*[\bar{l}_{\tilde{x}}(t)] = 2c_0 n_t^* = 0$ and $\bar{l}_{xx}(t) = 2\ell_{\alpha_t}$, the drivers of (5.15) and (5.16) reduce to $2\ell_{\alpha_t} X_t^*$ and $2\ell_{\alpha_t}$, with zero terminal conditions. Itô's formula for $2\phi_{\alpha_t}(t) X_t^*$ and $2\phi_{\alpha_t}(t)$, with (6.1) and $\lambda_{ii} = -\sum_{j \neq i} \lambda_{ij}$, shows that $p, q, P$ are as stated, with $\tilde{q} = Q = \widetilde{Q} = 0$, $k_t^{ij} = 2(\phi_j(t) - \phi_i(t)) X_t^*$ and $K_t^{ij} = 2(\phi_j(t) - \phi_i(t))$. Hence $\bar{q}_t = 2\phi_{\alpha_t}(t) \int_0^1 \kappa_t^*(\theta)\, d\theta = 0$, $\langle q_t, \sigma(t) \rangle = 2\phi_{\alpha_t}(t) \int_0^1 |\kappa_t^*(\theta)|^2 d\theta = 2\phi_{\alpha_t}(t)$ and, for $a \in U$,

$$\mathcal{H}(t,a) - \bar{\mathcal{H}}(t) = a\, p_t - 2\phi_{\alpha_t}(t),$$

$$\frac{1}{2} P_t \int_U |a - a'|^2 \mu_t^*(da') = \phi_{\alpha_t}(t) \cdot \frac{(a+1)^2 + (a-1)^2}{2} = 2\phi_{\alpha_t}(t),$$

whose sum is $a\, p_t = 2a\, \phi_{\alpha_t}(t) X_t^*$. $X_t^*$ being centred and independent of $\mathcal{F}_t^Y$, its conditional expectation given $\mathcal{F}_t^Y$ vanishes: (5.19) holds with equality. $\square$

*Remark* 6.2. Here $\mathbb{E}^*[\mathcal{H}(t,a) - \bar{\mathcal{H}}(t) \mid \mathcal{F}_t^Y] = -2\phi_{\alpha_t}(t) < 0$ for $t < T$: the optimal relaxed control does not minimise the Hamiltonian, and (5.19) holds only because of the second-order term. Moreover, by (6.2), the chattering controls $u^n$ of Lemma 4.1, which alternate between $-1$ and $1$ on the two halves of each $\Delta_j^n$, satisfy $|A_t^{u^n}| \leq 2\delta_n$, hence $J(u^n) - J_* \leq C\delta_n^2$.

## 7. Concluding remarks

The following questions remain open: existence of an optimal relaxed control adapted to the observation filtration (Remark 4.6); control-dependent observation and jump coefficients, as in [12]; removal of the time-regularity assumption (A3).

Department of Mathematics and ICT, Baku Eurasian University, Baku, Azerbaijan, and Department of Information Technology, Baku Higher Oil School, Baku, Azerbaijan
*Email address*: cavad.esedzade@baau.edu.az, cavad.asadzade@bhos.edu.az

Department of Mathematics, Yaşar University, İzmir, Türkiye
*Email address*: shahlar.meherrem@yasar.edu.tr

Department of Mathematics, Eastern Mediterranean University, Famagusta, North Cyprus
*Email address*: nazim.mahmudov@emu.edu.tr